\documentclass[11pt,a4paper]{article}
\usepackage[T1]{fontenc}
\usepackage[utf8]{inputenc}
\usepackage{lmodern}
\usepackage{amsmath,amssymb,amsthm,mathtools,esint}
\usepackage[a4paper,margin=23.5mm]{geometry}
\usepackage{enumitem,booktabs,microtype,needspace}
\usepackage[hidelinks,unicode,hyperfootnotes=false]{hyperref}
\hypersetup{pdflang={en},pdfauthor={Ti Ren Huang, Bian Yao Kai},pdftitle={Poincaré Inequalities under Metric Doubling Deformations of the First Heisenberg Group}}
\allowdisplaybreaks[1]
\setlist[enumerate]{label=\textup{(\roman*)},leftmargin=2.6em,itemsep=0.2em,topsep=0.3em}
\theoremstyle{plain}
\newtheorem{theorem}{Theorem}[section]
\newtheorem{lemma}[theorem]{Lemma}
\newtheorem{proposition}[theorem]{Proposition}

\theoremstyle{definition}

\numberwithin{equation}{section}
\makeatletter
\renewcommand{\@maketitle}{%
  \newpage%
  \begin{center}%
    {\Large\bfseries \@title\par}%
    \vskip 1em%
    {\normalsize\lineskip .5em%
      \begin{tabular}[t]{c}\@author\end{tabular}\par}%
    \ifx\@date\@empty\else\vskip 1em{\large\@date}\fi%
  \end{center}%
  \par\nointerlineskip}
\makeatother
\title{Poincaré Inequalities under Metric Doubling Deformations\\
of the First Heisenberg Group}
\author{Ti Ren Huang$^{1,\ast}$, Bian Yao Kai$^{2}$\\[0.6em]
\small $^{1}$School of Science, Zhejiang Sci-Tech University\\
\small 928 Second Avenue, Qiantang District, Hangzhou 310018, China\\[0.3em]
\small $^{2}$School of Mathematical Sciences, East China Normal University\\
\small 500 Dongchuan Road, Shanghai 200241, China\\[0.4em]
\footnotesize E-mail: \href{mailto:htiren@zstu.edu.cn}{htiren@zstu.edu.cn};
\href{mailto:bianyaokai0322@163.com}{bianyaokai0322@163.com}.}
\date{}
\begin{document}
\maketitle
\begingroup
\renewcommand{\thefootnote}{\ensuremath{\ast}}
\footnotetext{Corresponding author: Ti Ren Huang}
\endgroup

\begin{abstract}
We construct a metric doubling deformation of the first Heisenberg
group for which the weak $(1,p)$-Poincaré inequality holds if and
only if $p>3-\log 3/\log 2$.
In particular, this gives a negative answer to Question~21 of
Heinonen and Semmes.
For a one-parameter family of distance weights, we determine the
sharp threshold for metric doubling and the exact range of
Poincaré exponents.
More generally, we prove that for any metric doubling measure
$w\,dm$, the weak $(1,1)$-Poincaré inequality holds in the
deformed space if and only if it holds in the original metric
with respect to $w^{3/4}\,dm$.
For distance weights associated with planar snowflake sets,
we obtain a sharp geometric characterization of this property.
\end{abstract}

\par\smallskip
% MSC2020: https://mathscinet.ams.org/msc/msc2020.html?btn=Current&t=30Lxx
%          https://mathscinet.ams.org/msc/msc2020.html?btn=Current&t=28Axx

\section{Introduction and main results}\label{sec:introduction}
In Euclidean space, metric doubling deformations preserve the weak
$(1,1)$-Poincaré inequality. We show that this conclusion fails in
the first Heisenberg group $\mathbb H^1$, giving a negative answer
to Question~21 of Heinonen and Semmes \cite{HS1997}. In fact, every interval
$(q,\infty)$ with $1<q\le 3-\log 3/\log 2$ occurs as the exact
range of Poincaré exponents for such a deformation.

The Euclidean result follows from the theory of strong $A_\infty$ weights
developed by David and Semmes \cite{DavidSemmes1990} and Semmes
\cite{Semmes1993,Semmes1996F,Semmes1996R}. For the formulation in terms of
upper gradients, see Kinnunen et al.~\cite[Proposition~6.10]{KinnunenEtAl2013}.
David, Pankka and Tyson \cite[Section~7]{DavidPankkaTyson2026} listed the
Heisenberg case as open in their survey.

We write points of $\mathbb H^1$ as $(z,t)\in\mathbb C\times\mathbb R$,
identifying $\mathbb C$ with $\mathbb R^2$. Let $d$ be the
Carnot--Carathéodory distance and $m$ Haar measure.
The space $(\mathbb H^1,d,m)$ supports a weak $(1,1)$-Poincaré inequality
in the upper gradient formulation \cite[Proposition~11.17]{HajlaszKoskela2000}.
For the underlying vector field inequality, see Jerison \cite{Jerison1986}. Given a doubling measure $\mu$ on $(\mathbb H^1,d)$,
set $D_\mu(x,x)=0$ and, for $x\ne y$, define
\begin{equation}\label{eq:Dmu}
 D_\mu(x,y)=
 \mu\!\left(\overline B_d(x,r)\cup\overline B_d(y,r)\right)^{1/4},
 \qquad r=d(x,y).
\end{equation}
We call $\mu$ \emph{metric doubling} if there is a metric $\delta$ on
$\mathbb H^1$ such that $\delta\asymp D_\mu$. Here $A\asymp B$ means that
$C^{-1}B\le A\le CB$ for a uniform constant $C\ge1$. We call
$(\mathbb H^1,\delta,\mu)$ the corresponding \emph{metric doubling deformation}.

As shown in Section~3.1, $(\mathbb H^1,\delta,\mu)$
is complete and Ahlfors $4$-regular, and the identity map
$\mathrm{id}\colon(\mathbb H^1,d)\to(\mathbb H^1,\delta)$
is quasisymmetric. Since $(\mathbb H^1,d,m)$ is a $4$-Loewner space,
so is $(\mathbb H^1,\delta,\mu)$ by
\cite{Tyson1998}.
Consequently, the latter space supports a weak
$(1,4)$-Poincaré inequality by
\cite{HK1998}.  By Keith and Zhong \cite{KeithZhong2008},
a weak $(1,p)$-Poincaré inequality holds for some $1<p<4$.
We determine the exact range of $p$ for powers of the distance
to a fixed cylinder.

\begin{theorem}\label{thm:poincare-failure}
Let $E_0$ be the boundary of the classical Koch snowflake with initial side
length one. Set $\beta_0=\log 4/\log 3$ and $\beta_c=(2+\beta_0)/3$.
Let $\mu_1=m$ and, for $\beta>1$, define
\[
 d\mu_\beta(z,t)=\operatorname{dist}_{\mathbb R^2}(z,E_0)^{4(\beta-1)}\,dm(z,t).
\]
\begin{enumerate}
\item The measure $\mu_\beta$ is metric doubling if and only if $1\le\beta\le\beta_0$. In
this range, let $\delta_\beta\asymp D_{\mu_\beta}$ be any metric and let $\nu_\beta$ be
either $\mu_\beta$ or $\mathcal H^4_{\delta_\beta}$. Then $(\mathbb
H^1,\delta_\beta,\nu_\beta)$ is Ahlfors $4$-regular and the identity map from $(\mathbb
H^1,d)$ to $(\mathbb H^1,\delta_\beta)$ is quasisymmetric.
\item For $1\le\beta\le\beta_0$ and $\delta_\beta,\nu_\beta$ as in \textup{(i)}, let
$\mathcal P_\beta$ consist of those $p\in[1,\infty)$ for which $(\mathbb
H^1,\delta_\beta,\nu_\beta)$ supports a weak $(1,p)$-Poincaré inequality. Then
\begin{equation}\label{eq:koch-spectrum}
 \mathcal P_\beta=
 \begin{cases}
 [1,\infty), & 1\le\beta\le\beta_c,\\[6pt]
 \left(4-\dfrac{2+\beta_0}{\beta},\infty\right),
    & \beta_c<\beta\le\beta_0.
 \end{cases}
\end{equation}
\end{enumerate}
\end{theorem}
At $\beta=\beta_c$ the endpoint $p=1$ is attained. Each
$\beta\in(\beta_c,\beta_0]$ gives a counterexample to Question~21.
Taking $\beta=(2+\beta_0)/(4-q)$ gives $\mathcal P_\beta=(q,\infty)$
for $1<q\le 3-\log 3/\log 2$.

We next characterize endpoint preservation in terms of the original
metric $d$. By Korte and Kansanen
\cite[Theorem~3.4]{KorteKansanen2011}, every metric doubling measure
on $\mathbb H^1$ has the form $w\,dm$ with $w\in A_\infty(m)$.

\begin{theorem}\label{thm:criterion}
Let $\mu=w\,dm$ be any metric doubling measure on $(\mathbb H^1,d)$. Fix a metric
$\delta\asymp D_\mu$ and let $\nu$ be either $\mu$ or $\mathcal H_\delta^4$. The
following conditions are equivalent.
\begin{enumerate}
\item $(\mathbb H^1,\delta,\nu)$ supports a weak $(1,1)$-Poincaré inequality.
\item $(\mathbb H^1,d,w^{3/4}\,dm)$ supports a weak $(1,1)$-Poincaré inequality.
\item There exist $c>0$ and $\Lambda\ge1$ with the following property. If $B$ is a
$d$-ball and $A\subset\mathbb H^1$ is measurable with $m(A\cap B)=m(B)/2$, then every
countable cover of $\partial A\cap\Lambda B$ by open $d$-balls $B_i$ satisfies
\begin{equation}\label{eq:half-cover}
 \sum_i\mu(B_i)^{3/4}\ge c\,\mu(B)^{3/4}.
\end{equation}
\end{enumerate}
\end{theorem}

Condition~\textup{(iii)} only requires testing sets that bisect
$B$ in Haar measure. The covering balls may have arbitrary radii.
To see why the exponent $3/4$ occurs in both \textup{(ii)} and
\textup{(iii)}, let $B=B_d(x,r)$ and $R=\mu(B)^{1/4}$.
By Lemma~\ref{lem:costs},
\[
 \frac{\mu(B_\delta(x,R))}{R}
 \asymp R^3=\mu(B)^{3/4}
 \asymp\frac{1}{r}\int_B w^{3/4}\,dm.
\]

In $\mathbb R^n$, $n\ge2$, Björn \cite[Theorem~1]{Bjorn2001} proved that
$w^{1-1/n}$ is $1$-admissible for every strong $A_\infty$ weight $w$.
Theorems~\ref{thm:poincare-failure} and~\ref{thm:criterion} show that the analogous
statement fails on $\mathbb H^1$ with homogeneous dimension four. Indeed, for
$\beta_c<\beta\le\beta_0$, the density $w=d\mu_\beta/dm$ is a strong $A_\infty$
weight, yet $w^{3/4}\,dm$ is doubling and fails to support the weak
$(1,1)$-Poincaré inequality in $d$.

For $p=1$, Wang and Yang \cite[Theorem~1.3]{WangYang2020} assume
$w=e^{4u}\in A_1$ in addition to their geometric hypotheses.
Their local Sobolev--Poincaré inequality uses $w\,dm$ for the
oscillation and $w^{3/4}\,dm$ for the horizontal gradient.
In Theorem~\ref{thm:criterion}\textup{(ii)}, the measure
$w^{3/4}\,dm$ appears on both sides.

For cylinders over planar snowflake sets, the endpoint criterion
can be expressed in terms of finite chains in the base.
Following the chain characterization of Tyson and Wu
\cite[Proposition~2.3]{TysonWu2005}, we call $E\subset\mathbb R^2$
a \emph{$\beta$-snowflake set}, $\beta>1$, if there exists
$C_E\ge1$ such that

\begin{equation}\label{eq:planar-chain}
 |z_n-z_0|^\beta
 \leq C_E\sum_{i=0}^{n-1}|z_{i+1}-z_i|^\beta
\end{equation}
for every finite chain $z_0,\ldots,z_n$ in $E$, $n\ge1$.

\Needspace{19\baselineskip}
\begin{theorem}\label{thm:deformation}
Let $1<\beta<2$ and let $E\subset\mathbb R^2$ be a nonempty closed $\beta$-snowflake set.
Write $S_E=E\times\mathbb R$ and $\rho_E(z,t)=\operatorname{dist}_{\mathbb R^2}(z,E)$.
Define
\begin{equation}\label{eq:weighted-length-distance}
 d\mu_E=\rho_E^{\,4(\beta-1)}\,dm,\qquad
 d_E(p,q)=\inf_\gamma\int_\gamma \rho_E^{\,\beta-1}\,ds_d,
\end{equation}
where the infimum is over all $d$-rectifiable curves from $p$ to $q$.
\begin{enumerate}
\item The measure $\mu_E$ is metric doubling, $d_E$ is a length metric, and for all
$p,q\in\mathbb H^1$,
\begin{equation}\label{eq:main-distance}
 d_E(p,q)\asymp D_{\mu_E}(p,q)\asymp d(p,q)
\bigl(\rho_E(p)+\rho_E(q)+d(p,q)\bigr)^{\beta-1}.
\end{equation}
For any metric $\delta\asymp D_{\mu_E}$, including $d_E$, the space $(\mathbb
H^1,\delta,\mu_E)$ is proper and Ahlfors $4$-regular, with $\mu_E\asymp\mathcal H_\delta^4$.
The identity map from $(\mathbb H^1,d)$ to $(\mathbb H^1,\delta)$ is quasisymmetric.
\item Let $\delta$ be as in \textup{(i)} and let $\nu$ be either $\mu_E$ or $\mathcal
H_\delta^4$. Then $(\mathbb H^1,\delta,\nu)$ supports a weak $(1,1)$-Poincaré inequality if
and only if there exists $C\ge1$ such that every finite chain $z_0,\ldots,z_n$ in $E$
satisfies
\begin{equation}\label{eq:sharp-chain}
 |z_n-z_0|^{3\beta-2}
 \le C\sum_{i=0}^{n-1}|z_{i+1}-z_i|^{3\beta-2}.
\end{equation}
\end{enumerate}
\end{theorem}

The distinction between the chain exponents $\beta$ and
$3\beta-2$ accounts for the two thresholds in
Theorem~\ref{thm:poincare-failure}.
Indeed, the largest chain exponent of the Koch snowflake
curve $E_0$ is $\beta_0$. Hence, for
$1<\beta\leq\beta_0$, the endpoint inequality holds
if and only if $3\beta-2\leq\beta_0$, or equivalently,
$\beta\leq\beta_c$.

For the Koch family, the endpoint inequality holds precisely
when the Hausdorff dimension of the cylinder in the deformed
metric is at least three.
The following theorem shows that this dimension alone does
not determine endpoint preservation for general planar
snowflake sets.

\Needspace{8\baselineskip}
\begin{theorem}\label{thm:dimension}
For $\beta=\beta_0$ there exist nonempty compact $\beta_0$-snowflake sets
$E_+,E_-\subset\mathbb R^2$ such that, in the notation of Theorem~\ref{thm:deformation},
\[
 \dim_{\mathrm H}(E_+\times\mathbb R,d_{E_+})
 =\dim_{\mathrm H}(E_-\times\mathbb R,d_{E_-})=3.
\]
The space $(\mathbb H^1,d_{E_+},\mu_{E_+})$ supports a weak $(1,1)$-Poincaré inequality,
whereas $(\mathbb H^1,d_{E_-},\mu_{E_-})$ fails to support it.
\end{theorem}

\section*{Methodology}
\addcontentsline{toc}{section}{Methodology}
We prove Theorem~\ref{thm:criterion} by comparing codimension-one
covering costs in the original and deformed metrics. To extend the
construction of Semmes \cite[Theorem~6.3]{Semmes1996N} to vertical
cylinders, we use a discrete Young estimate to control signed area.
Projection and horizontal lifting reduce the endpoint inequality to
a planar chain condition. For the Koch snowflake, the two chain
exponents $\beta$ and $3\beta-2$ yield distinct thresholds for metric
doubling and endpoint preservation. This gap gives a negative answer
to Question~21. We establish the sharp range in Theorem~\ref{thm:poincare-failure} using weighted Poincaré
inequalities and averages of cutoffs with disjoint transition layers.

% Before submission, confirm the earlier model number(s), the full extent
% of assistance, the authors' verification and any other software used.
We used ChatGPT (OpenAI) to help draft and revise parts of the
introduction and Sections~\ref{sec:criterion}--\ref{sec:poincare-failure}
and to review the proofs of Theorems~\ref{thm:poincare-failure}--\ref{thm:dimension}.
Its report examined the signed area estimate in Lemma~\ref{lem:signed-area},
the lifting argument in Proposition~\ref{prop:weighted-lift} and the
energy bound~\eqref{eq:endpoint-energy}. We incorporated its suggested
text on the Lipschitz test in Section~\ref{subsec:endpoint-characterizations},
the single-cutoff argument for $p=1$ in Section~\ref{subsec:critical-poincare} and
the comparison of local Hausdorff measures in Section~\ref{subsec:equal-dimension}.
We used OpenAI's Codex (GPT-6) to draft this section from the
manuscript and the review.
\newpage

\section{Preliminaries}\label{sec:preliminaries}
Throughout the paper, $B_\delta(p,r)$ and $\overline B_\delta(p,r)$
denote the open and closed balls of radius $r$ centered at $p$
in the metric $\delta$, respectively. For $B=B_\delta(p,r)$ and
$\lambda>0$, we write $\lambda B=B_\delta(p,\lambda r)$.
We denote by $\mathcal H_\delta^Q$ the $Q$-dimensional Hausdorff
measure associated with $\delta$ and by $D(z,r)$ the open
Euclidean disk in $\mathbb R^2$.
We write $A\lesssim B$ if $A\le CB$ for a constant $C>0$
independent of the points and scales under consideration.
Subscripts indicate additional dependence. The constant $C$
may vary from one occurrence to the next.

\subsection{The Heisenberg group}\label{subsec:heisenberg}

We identify $\mathbb C$ with $\mathbb R^2$ and write
$z=(x,y)$ and $z'=(x',y')$. Let
$\omega(z,z')=xy'-yx'$ be the standard symplectic form on
$\mathbb R^2$. The group law on
$\mathbb H^1=\mathbb R^2\times\mathbb R$ is given by
\[
 (z,t)(z',t')=
 \left(z+z',t+t'+\tfrac12\omega(z,z')\right).
\]
The identity is $(0,0)$ and the inverse of $(z,t)$ is $(-z,-t)$. The horizontal
distribution is spanned by the left-invariant vector fields
\[
 X=\partial_x-\frac y2\partial_t,
 \qquad
 Y=\partial_y+\frac x2\partial_t.
\]
An absolutely continuous curve
$\gamma:[a,b]\to\mathbb H^1$, $\gamma(s)=(z(s),t(s))$,
is horizontal if
\[
 \dot t(s)=\tfrac12\omega(z(s),\dot z(s))
 \quad\text{for almost every }s\in[a,b].
\]
The length of a horizontal curve $\gamma$ is
\[
 \ell(\gamma)=\int_a^b|\dot z(s)|\,ds.
\]
The Carnot--Carathéodory distance $d(p,q)$ is the infimum
of the lengths of all horizontal curves joining $p$ to $q$.
By the standard comparison with the homogeneous gauge
\cite{KR1985,KR1995,Pansu1989}, we have
\begin{equation}\label{eq:gauge}
 d(0,(z,t))\asymp |z|+|t|^{1/2}.
\end{equation}
By left invariance,
\begin{equation}\label{eq:two-point-gauge}
 d((z,t),(z',t'))\asymp
 |z'-z|+
 \left|t'-t-\tfrac12\omega(z,z')\right|^{1/2}.
\end{equation}
It follows from \eqref{eq:two-point-gauge} that $d$
induces the Euclidean topology and that closed $d$-balls
are compact. Since $d$ is a length metric,
$(\mathbb H^1,d)$ is geodesic.

The Heisenberg dilations
$\mathcal D_r(z,t)=(rz,r^2t)$, $r>0$, satisfy
\[
 d(\mathcal D_r p,\mathcal D_r q)=r d(p,q),
 \qquad m(\mathcal D_r A)=r^4m(A),
\]
where $dm=dx\,dy\,dt$ is the Haar measure on $\mathbb H^1$.
By left invariance and homogeneity, 
\begin{equation}\label{eq:haar-ball}
 m(B_d(p,r))=c_d r^4,
 \qquad c_d=m(B_d(0,1))\in(0,\infty).
\end{equation}
Thus $(\mathbb H^1,d,m)$ is Ahlfors $4$-regular.
The horizontal projection $\pi(z,t)=z$ is $1$-Lipschitz
by the length formula for horizontal curves. 

Let $E\subset\mathbb R^2$ be a nonempty closed set and
$S_E=E\times\mathbb R$. Then
\begin{equation}\label{eq:distance-to-cylinder}
 \rho_E(z,t):=\operatorname{dist}_{\mathbb R^2}(z,E)
 =\operatorname{dist}_d((z,t),S_E).
\end{equation}
Indeed, since $\pi$ is $1$-Lipschitz,
$\rho_E(z,t)\le\operatorname{dist}_d((z,t),S_E)$.
For the reverse inequality, choose $a\in E$ such that
$|z-a|=\rho_E(z,t)$. The horizontal lift of the segment
$[z,a]$ starting at $(z,t)$ has length $|z-a|$ and
terminates at $(a,t+\tfrac12\omega(z,a))\in S_E$.
This proves \eqref{eq:distance-to-cylinder}. In particular,
$\rho_E$ is $1$-Lipschitz with respect to $d$.

\subsection{Metric doubling measures and Poincaré inequalities}\label{subsec:metric-measure}

A Borel regular measure $\nu$ on a metric space $(X,\delta)$ is doubling if every ball
has positive finite measure and there is a constant $C_\nu\geq1$ such that
\[
 \nu(B_\delta(x,2r))\leq C_\nu\nu(B_\delta(x,r))
 \qquad(x\in X,\ r>0).
\]
We call $(X,\delta,\nu)$ Ahlfors $Q$-regular if some $C\ge1$ satisfies
\[
 C^{-1}r^Q\leq\nu(B_\delta(x,r))\leq Cr^Q
\]
for all $x\in X$ and $0<r<\operatorname{diam}_\delta X$. On the unbounded proper Ahlfors
$Q$-regular spaces considered here, $\nu\asymp\mathcal H_\delta^Q$
\cite{Heinonen2001}.

For a metric doubling measure $\mu$ on $\mathbb H^1$, we call $C\ge1$ a comparison constant
for the metric $\delta$ if
\begin{equation}\label{eq:metric-doubling}
 C^{-1}D_\mu(p,q)\leq\delta(p,q)\leq CD_\mu(p,q)
 \qquad(p,q\in\mathbb H^1).
\end{equation}
Doubling allows us to replace the closed balls in \eqref{eq:Dmu} by open balls at the
expense of a fixed factor. A density $w$ is a strong $A_\infty$ weight if $w\,dm$ is metric
doubling \cite{KorteKansanen2011,Semmes1993}. For $1<q<\infty$, a locally integrable weight $v$,
positive almost everywhere, belongs to $A_q(m)$ if
\[
 [v]_{A_q}
 :=
 \sup_B
 \left(\fint_B v\,dm\right)
 \left(\fint_B v^{-1/(q-1)}\,dm\right)^{q-1}
 <\infty,
\]
where the supremum is taken over all $d$-balls.

We recall a standard chain criterion for comparability
with a metric, following
\cite{KorteKansanen2011}.
Let $D:X\times X\to[0,\infty)$ be symmetric and satisfy
$D(x,y)=0$ if and only if $x=y$. Then $D$ is comparable
to a metric if and only if there exists $C\ge1$ such that
\begin{equation}\label{eq:abstract-chain}
 D(x_0,x_n)\le C\sum_{i=0}^{n-1}D(x_i,x_{i+1})
\end{equation}
for every finite chain $x_0,\ldots,x_n\in X$, $n\ge1$.
Indeed, necessity follows from the triangle inequality.
Conversely, if \eqref{eq:abstract-chain} holds, then
\begin{equation}\label{eq:chain-metric}
 d_D(x,y)=\inf\left\{
 \sum_{i=0}^{n-1}D(x_i,x_{i+1}):
 n\ge1,\ x_0=x,\ x_n=y
 \right\}
\end{equation}
defines a metric satisfying
$C^{-1}D\le d_D\le D$. The bounds follow from
\eqref{eq:abstract-chain} and the chain consisting of a
single edge, while the triangle inequality follows by
concatenating chains.

A homeomorphism $f:(X,d_X)\to(Y,d_Y)$ is quasisymmetric if some homeomorphism
$\eta:[0,\infty)\to[0,\infty)$ satisfies
\[
 \frac{d_Y(f(x),f(a))}{d_Y(f(x),f(b))}
 \leq
 \eta\!\left(\frac{d_X(x,a)}{d_X(x,b)}\right)
\]
for all distinct $x,a,b\in X$.

Let $U\subset X$ and $u:U\to\mathbb R$. A Borel function
$g:U\to[0,\infty]$ is an upper gradient of $u$ in $U$ if
\[
 |u(\gamma(b))-u(\gamma(a))|
 \le\int_\gamma g\,ds_\delta
\]
for every rectifiable curve $\gamma:[a,b]\to U$,
where $ds_\delta$ denotes arc length with respect to $\delta$.
For further background on upper gradients, see
\cite{HajlaszKoskela2000,HK1998,HKST2015,Shanmugalingam2000}.

For a measurable set $A$ with $0<\nu(A)<\infty$ and
$u\in L^1(A,\nu)$, we write
\[
 u_{A,\nu}=\fint_A u\,d\nu
 :=\frac{1}{\nu(A)}\int_Au\,d\nu.
\]
For $1\le p<\infty$, we say that $(X,\delta,\nu)$ supports
a weak $(1,p)$-Poincaré inequality if there exist constants
$C_P>0$ and $\lambda\ge1$ such that
\begin{equation}\label{eq:poincare}
 \fint_B|u-u_{B,\nu}|\,d\nu
 \le C_Pr
 \left(\fint_{\lambda B}g^p\,d\nu\right)^{1/p}
\end{equation}
for every ball $B=B_\delta(x,r)$, every
$u\in C(\lambda B)\cap L^1(\lambda B,\nu)$ and every
upper gradient $g$ of $u$ in $\lambda B$. 
When $\nu$ is doubling and $p=1$, \eqref{eq:poincare}
is equivalent to
\begin{equation}\label{eq:poincare-integral}
 \int_B|u-u_{B,\nu}|\,d\nu
 \le Cr\int_{\lambda B}g\,d\nu,
\end{equation}
since $\nu(\lambda B)\asymp_\lambda\nu(B)$.
On the unbounded proper spaces considered here, this is equivalent
to the formulation of Heinonen and Semmes \cite[pp.~6--7]{HS1997},
who require only continuity of $u$ on the dilated ball.
Indeed, if $u\in C(2\lambda B)$, then $u$ is bounded on the compact
set $\overline{\lambda B}\subset 2\lambda B$. We may therefore
apply \eqref{eq:poincare-integral} to the restrictions of $u$ and
$g$ to $\lambda B$ and enlarge the domain of integration on the
right to $2\lambda B$. The converse follows by restricting the test class.

\subsection{Characterizations of the endpoint Poincaré inequality}
\label{subsec:endpoint-characterizations}

Throughout this subsection, let $(X,D)$ be a complete
metric space equipped with a doubling measure $\eta$.
We recall two characterizations of the weak
$(1,1)$-Poincaré inequality.

For a locally Lipschitz function $u$ on $X$, define
\[
 \operatorname{Lip}_D u(x)
 =
 \limsup_{\substack{y\to x\\y\ne x}}
 \frac{|u(y)-u(x)|}{D(x,y)},
\]
with $\operatorname{Lip}_D u(x)=0$ at isolated points.
The function $\operatorname{Lip}_D u$ is an upper gradient
of $u$, as follows by differentiation along curves
parametrized by arc length.

By Korte and Lahti \cite[Theorem~3.1]{KorteLahti2014},
the weak $(1,1)$-Poincaré inequality for locally integrable
functions on $X$ and their $1$-weak upper gradients is
equivalent to testing \eqref{eq:poincare} with $p=1$
on compactly supported Lipschitz functions $u$ with
$g=\operatorname{Lip}_D u$. This test therefore implies
the inequality for upper gradients, since every upper
gradient is a $1$-weak upper gradient. Conversely, the
inequality for upper gradients implies the test because
$\operatorname{Lip}_D u$ is itself an upper gradient of $u$.

To recover the local formulation in \eqref{eq:poincare},
let $u\in C(2\lambda B)\cap L^1(2\lambda B,\eta)$ and
let $g$ be an upper gradient of $u$ in $2\lambda B$.
Extend $u$ by zero outside $2\lambda B$.
The resulting function belongs to $L^1(X,\eta)$.
Set
\[
 G=
 \begin{cases}
 g, & \text{on }\lambda B,\\
 +\infty, & \text{on }X\setminus\lambda B.
 \end{cases}
\]
Then $G$ is an upper gradient of the extension.
Indeed, every nonconstant rectifiable curve meeting
$X\setminus 2\lambda B$ has positive length outside
$\lambda B$, while on curves contained in $2\lambda B$
the assertion follows from $G\ge g$.
Applying the global inequality and using doubling gives
\eqref{eq:poincare} with dilation $2\lambda$.

The second characterization is given in terms of a
relative isoperimetric inequality. For $F\subset X$,
define the codimension-one Hausdorff measure by
\begin{equation}\label{eq:codim-one}
 \mathcal C_{D,\eta}(F)=
 \lim_{\epsilon\downarrow0}\inf\left\{
 \sum_i\frac{\eta(B_D(x_i,r_i))}{r_i}\,\bigg|\,
 F\subset\bigcup_i B_D(x_i,r_i),\
 0<r_i<\epsilon
 \right\},
\end{equation}
where the infimum is taken over all countable covers.
The set function $\mathcal C_{D,\eta}$ is a metric outer
measure and hence a measure on the Borel subsets of $X$.

By Korte and Lahti
\cite[Theorem~1.1 and (1.5)]{KorteLahti2014},
the weak $(1,1)$-Poincaré inequality is quantitatively
equivalent to the existence of constants $C>0$ and
$\lambda\ge1$ such that
\begin{equation}\label{eq:KL}
 \min\{\eta(A\cap V),\eta(V\setminus A)\}
 \le CR\,\mathcal C_{D,\eta}(\partial A\cap\lambda V)
\end{equation}
for every $\eta$-measurable set $A\subset X$ and every
ball $V=B_D(x,R)$, where $\partial A$ denotes the
topological boundary of $A$. Here we have used the
doubling property of $\eta$ to absorb the factor
$\eta(V)/\eta(\lambda V)$ into the constant.

\section{Endpoint criteria for metric doubling measures}\label{sec:criterion}

In this section we prove Theorem~\ref{thm:criterion}. We first compare
the codimension-one covering costs in $(\mathbb H^1,\delta,\mu)$ and
$(\mathbb H^1,d,w^{3/4}\,dm)$. We then show how the boundary estimate
for sets that bisect balls in Haar measure yields a relative
isoperimetric inequality for arbitrary measurable sets.

\subsection{Comparison of balls and covering costs}

Throughout this section, let $d\mu=w\,dm$ be a metric doubling
measure on $(\mathbb H^1,d)$ and let $\delta\asymp D_\mu$ be a metric.
Set
\[
 d\zeta=w^{3/4}\,dm,
 \qquad M_x(r)=\mu(B_d(x,r))^{1/4}.
\]

\Needspace{14\baselineskip}
\begin{lemma}\label{lem:costs}
For each $x\in\mathbb H^1$, the function $M_x$ is a strictly
increasing bijection of $(0,\infty)$ onto itself. Let
\[
 B=B_d(x,r),\qquad R=M_x(r),\qquad V=B_\delta(x,R).
\]
Then the following assertions hold.
\begin{enumerate}
\item For every $a\ge1$ there exists $C_a\ge1$, independent of
$x$ and $r$, such that
\begin{equation}\label{eq:corresponding-balls}
 aB\subset C_aV,\qquad aV\subset C_aB.
\end{equation}
\item The codimension-one covering costs satisfy
\begin{equation}\label{eq:boundary-cost}
 \frac{\zeta(B)}{r}
 \asymp\mu(B)^{3/4}=R^3
 \asymp\frac{\mu(V)}{R}.
\end{equation}
\item The space $(\mathbb H^1,\delta,\mu)$ is proper and
Ahlfors $4$-regular, with
$\mu\asymp\mathcal H_\delta^4$.
Moreover, the identity map
$\mathrm{id}\colon(\mathbb H^1,d)\to(\mathbb H^1,\delta)$
is quasisymmetric.
\end{enumerate}
\end{lemma}

\begin{proof}
The space $(\mathbb H^1,d,m)$ is complete and Ahlfors $4$-regular
and supports a weak $(1,1)$-Poincaré inequality. By Korte and
Kansanen \cite[Theorem~3.4 and Corollary~4.21]{KorteKansanen2011},
we have $w\in A_q(m)$ for some $q>1$.  Jensen's inequality gives
$[w^{3/4}]_{A_q}\le [w]_{A_q}^{3/4}$, where $[\,\cdot\,]_{A_q}$
denotes the Muckenhoupt constant.
For $v\in\{w,w^{3/4}\}$, write $d\eta=v\,dm$.
By Hölder's inequality and the $A_q$ condition, for every
measurable set $F\subset B$ we have
\begin{equation}\label{eq:mass-lower}
 \left(\frac{m(F)}{m(B)}\right)^q
 \le \frac{\eta(F)}{m(B)}
 \left(\fint_B v^{-1/(q-1)}\,dm\right)^{q-1}
 \le [v]_{A_q}\frac{\eta(F)}{\eta(B)}.
\end{equation}
Taking $F=\tfrac12 B$ shows that both $\mu$ and $\zeta$ are
doubling with respect to $d$. Since $0<w<\infty$ almost everywhere,
$m$, $\mu$ and $\zeta$ have the same null sets.

We first establish the basic properties of $M_x$.
By \eqref{eq:haar-ball}, every $d$-sphere is Haar null
and every nonempty open annulus has positive Haar measure. Hence $M_x$ is continuous and strictly increasing.
Applying \eqref{eq:mass-lower} to $2B\setminus B$ in $2B$ gives
\[
 \frac{\mu(2B\setminus B)}{\mu(2B)}
 \ge \frac{1}{[w]_{A_q}}
 \left(\frac{m(2B\setminus B)}{m(2B)}\right)^q
 =\frac{1}{[w]_{A_q}}\left(\frac{15}{16}\right)^q.
\]
Together with doubling, this yields
\begin{equation}\label{eq:scale-growth}
 (1+c)M_x(r)\le M_x(2r)\le C M_x(r)
\end{equation}
for uniform constants $c>0$ and $C\ge1$. Iteration gives
$M_x(0+)=0$ and $M_x(\infty)=\infty$, so $M_x$ is onto.
Iterating the upper and lower bounds, respectively, we obtain
for every $a>0$
\begin{equation}\label{eq:scale-comparison}
 M_x(ar)\asymp_a M_x(r),
 \qquad M_x^{-1}(aR)\asymp_a M_x^{-1}(R).
\end{equation}
We now prove \textup{(i)}. 

By \eqref{eq:Dmu}, doubling and the comparison $\delta\asymp D_\mu$,
\begin{equation}\label{eq:delta-scale}
 \delta(x,y)\asymp M_x(d(x,y)),\qquad x\ne y.
\end{equation}
If $y\in aB$, then $\delta(x,y)\lesssim M_x(ar)\lesssim_a R$.
If $y\in aV$, then $d(x,y)\le M_x^{-1}(CaR)\lesssim_a r$.
This proves \eqref{eq:corresponding-balls}.

To prove \textup{(ii)}, we use the power mean inequality and
the $A_q$ condition to obtain
\[
 \fint_B w\,dm
 \ge \left(\fint_B w^{3/4}\,dm\right)^{4/3}
 \ge \left(\fint_B w^{-1/(q-1)}\,dm\right)^{1-q}
 \ge \frac{1}{[w]_{A_q}}\fint_B w\,dm.
\]
Thus \eqref{eq:haar-ball} gives
\begin{equation}\label{eq:power-mass}
 \zeta(B)\asymp m(B)^{1/4}\mu(B)^{3/4}
 \asymp r\mu(B)^{3/4}.
\end{equation}
By \eqref{eq:scale-comparison} and \eqref{eq:delta-scale},
\[
 B_d(x,r/L)\subset V\subset B_d(x,Lr)
\]
for some uniform $L\ge1$. Since $\mu$ is doubling with respect to
$d$, we have $\mu(V)\asymp\mu(B)=R^4$. Combining this with
\eqref{eq:power-mass} proves \eqref{eq:boundary-cost}.

We finally prove \textup{(iii)}.
By \eqref{eq:delta-scale}, $d$ and $\delta$ induce the same
topology, and every closed $\delta$-ball is a closed subset of
a compact $d$-ball. Thus $(\mathbb H^1,\delta)$ is proper.
Since $M_x$ is onto, \eqref{eq:boundary-cost} gives
$\mu(B_\delta(x,R))\asymp R^4$ for all $x\in\mathbb H^1$ and
$R>0$. Hence $(\mathbb H^1,\delta,\mu)$ is Ahlfors $4$-regular
and $\mu\asymp\mathcal H_\delta^4$.
Moreover, dyadic iteration of \eqref{eq:scale-growth} gives
\[
 \frac{M_x(s)}{M_x(r)}
 \lesssim \max\{(s/r)^{\alpha_-},(s/r)^{\alpha_+}\},
 \qquad s,r>0,
\]
where $\alpha_-=\log_2(1+c)$ and $\alpha_+=\log_2 C$.
Together with \eqref{eq:delta-scale}, this shows that
$\mathrm{id}\colon(\mathbb H^1,d)\to(\mathbb H^1,\delta)$
is quasisymmetric.
\end{proof}

\subsection{From bisection of balls to relative isoperimetry}

\begin{proof}[Proof of Theorem~\ref{thm:criterion}]
By Lemma~\ref{lem:costs}\textup{(iii)},
$\mu\asymp\mathcal H_\delta^4$.  For every ball $V$ and every
$u\in L^1(V,\nu)$,
\[
 \inf_{a\in\mathbb R}\fint_V|u-a|\,d\nu
 \le \fint_V|u-u_{V,\nu}|\,d\nu
 \le 2\inf_{a\in\mathbb R}\fint_V|u-a|\,d\nu.
\]
Thus comparable measures give comparable mean oscillations and
comparable averages of nonnegative functions. Since upper gradients
depend only on the metric, we may take $\nu=\mu$ in~\textup{(i)}.

We treat \textup{(i)} and \textup{(ii)} simultaneously.
In case \textup{(i)}, take $(D,\eta)=(\delta,\mu)$
and set $t_x(r)=M_x(r)$.
In case \textup{(ii)}, take $(D,\eta)=(d,\zeta)$
and set $t_x(r)=r$.

For $B=B_d(x,r)$, write $\widehat B=B_D(x,t_x(r))$.
By Lemma~\ref{lem:costs},
\begin{equation}\label{eq:unified-cost}
 \frac{\eta(\widehat B)}{t_x(r)}
 \asymp\frac{\eta(B)}{t_x(r)}
 \asymp\mu(B)^{3/4}.
\end{equation}
For every $a\ge1$ we also have
\[
 aB\subset C_a\widehat B,\qquad a\widehat B\subset C_aB,
\]
where we may take $C_a=a$ in case \textup{(ii)}. In either case $\eta$
is doubling with respect to both $d$ and $D$.
We prove that $(\mathbb H^1,D,\eta)$ supports a weak
$(1,1)$-Poincaré inequality if and only if \textup{(iii)} holds.

Suppose that the inequality holds with dilation $\lambda$.
Fix $B=B_d(x,r)$ and a measurable set $A$ with
$m(A\cap B)=m(B)/2$. Let $t=t_x(r)$ and $V=C_1\widehat B$.
The ball inclusions above give
\[
 B\subset V,\qquad
 \overline{\lambda V}\subset 2\lambda V\subset\Lambda B
\]
for a uniform $\Lambda\ge1$. By doubling and
\eqref{eq:unified-cost}, $\eta(V)\asymp\eta(B)$.
Applying \eqref{eq:mass-lower} to $A\cap B$ and $B\setminus A$
gives a uniform constant $c_0>0$ such that
\begin{equation}\label{eq:balanced-mass}
 \min\{\eta(A\cap B),\eta(B\setminus A)\}\ge c_0\eta(V).
\end{equation}
Let $\{B_i\}$ be a countable cover of $\partial A\cap\Lambda B$
by open $d$-balls. Since the two metrics induce the same topology
and $D$ is proper, we may extract a finite subcover of
$\partial A\cap\overline{\lambda V}$, retaining only balls that
meet this compact set. It suffices to prove \eqref{eq:half-cover}
for the retained balls.

Write $B_i=B_d(x_i,r_i)$. If $r_i\ge r$ for some $i$, then
$B\subset(\Lambda+2)B_i$, and \eqref{eq:half-cover} follows by
doubling. Otherwise $B_i\subset(\Lambda+2)B$ for every $i$.
Since $r_i<r$ and $\mu(B_i)\lesssim\mu(B)$, we have
$t_{x_i}(r_i)\lesssim t$ for both choices of $(D,\eta)$.
Let $V_i=C_1\widehat B_i=B_D(x_i,t_i)$, where
$t_i=C_1t_{x_i}(r_i)$. Then $B_i\subset V_i$, $t_i\lesssim t$
and, by \eqref{eq:unified-cost},
\[
 \frac{\eta(V_i)}{t_i}\asymp\mu(B_i)^{3/4}.
\]
Set $J=\sum_i\mu(B_i)^{3/4}$ over the retained balls. By doubling,
\[
 \eta\left(\bigcup_i2V_i\right)
 \le\sum_i\eta(2V_i)
 \lesssim\sum_i t_i\mu(B_i)^{3/4}
 \lesssim tJ.
\]
If the left-hand side is at least $c_0\eta(V)/2$, then
$J\gtrsim\eta(V)/t\asymp\mu(B)^{3/4}$, as required.

We may therefore assume that
$\eta(\bigcup_i2V_i)<c_0\eta(V)/2$. Define on $\lambda V$
\[
 u=\mathbf1_A\min\left\{1,\inf_i
 \frac{\operatorname{dist}_D(\,\cdot\,,V_i)}{t_i}\right\},
 \qquad
 g=\sum_i\frac{\mathbf1_{3V_i}}{t_i},
\]
with $\inf\varnothing=+\infty$.
The function $u$ vanishes in a neighborhood of every point of
$\partial A\cap\lambda V$, and $\mathbf1_A$ is locally constant
off $\partial A$. Hence $u$ is locally Lipschitz, since the
minimum involves only finitely many Lipschitz functions.
Each truncated distance is $t_i^{-1}$-Lipschitz and equals one
outside $2V_i$. Its pointwise Lipschitz constant is therefore
bounded by $t_i^{-1}\mathbf1_{3V_i}$. Taking the minimum gives
$\operatorname{Lip}_D u\le g$, so $g$ is an upper gradient of $u$.

Outside $\bigcup_i2V_i$, the function $u$ agrees with $\mathbf1_A$.
By \eqref{eq:balanced-mass}, each of the sets
$V\cap\{u=0\}$ and $V\cap\{u=1\}$ has $\eta$-measure at least
$c_0\eta(V)/2$. Since $0\le u_{V,\eta}\le1$, we obtain
\[
 \int_V|u-u_{V,\eta}|\,d\eta\ge\frac{c_0}{2}\eta(V).
\]
Applying \eqref{eq:poincare-integral} on $V$ and using doubling,
we conclude that
\[
 \eta(V)\lesssim t\int_{\lambda V}g\,d\eta
 \lesssim t\sum_i\frac{\eta(V_i)}{t_i}\lesssim tJ.
\]
Thus $\mu(B)^{3/4}\asymp\eta(V)/t\lesssim J$ by
\eqref{eq:unified-cost}. This proves \eqref{eq:half-cover}.

Assume \textup{(iii)} and write $\mathcal C=\mathcal C_{D,\eta}$.
Let $B$ be a $d$-ball and $A$ a measurable set with
$m(A\cap B)=m(B)/2$. Fix $\epsilon>0$ and cover
$\partial A\cap\Lambda B$ by $D$-balls $V_i=B_D(x_i,R_i)$
with $0<R_i<\epsilon$. Choose $r_i$ so that $t_{x_i}(r_i)=R_i$
and set $B_i=B_d(x_i,r_i)$. Then $V_i=\widehat B_i\subset C_1B_i$.
Since \textup{(iii)} imposes no restriction on the radii of
the covering balls, we may apply \eqref{eq:half-cover} to
$\{C_1B_i\}$. By doubling and \eqref{eq:unified-cost},
\[
 \mu(B)^{3/4}
 \lesssim\sum_i\mu(C_1B_i)^{3/4}
 \lesssim\sum_i\mu(B_i)^{3/4}
 \asymp\sum_i\frac{\eta(V_i)}{R_i}.
\]
Taking the infimum over all such covers and letting
$\epsilon\downarrow0$ in \eqref{eq:codim-one} gives
\begin{equation}\label{eq:half-H}
 \mu(B)^{3/4}\lesssim\mathcal C(\partial A\cap\Lambda B)
 \quad\text{whenever }m(A\cap B)=m(B)/2.
\end{equation}
We now remove the bisection hypothesis. Fix $B=B_d(x,r)$ and
a measurable set $A$. Replacing $A$ by its complement if
necessary, assume that $m(A\cap B)\le m(B)/2$.
We claim that every Haar density point $y$ of $A$ in $B$
belongs to a ball $b_y\subset B$ bisected by $A$ in Haar measure.

Let $s\mapsto x_s$, $0\le s\le1$, be a constant-speed
$d$-geodesic from $y$ to $x$. For $0<s\le1$, set
\[
 B_s=B_d(x_s,sr),\qquad
 \Theta(s)=\frac{m(A\cap B_s)}{m(B_s)}.
\]
Since $d(x_s,y)=s d(x,y)$ and $d(x_s,x)=(1-s)d(x,y)$,
\[
 y\in B_s\subset B\cap B_d(y,2sr).
\]
As $s'\to s>0$, the functions $\mathbf1_{B_{s'}}$ converge to
$\mathbf1_{B_s}$ off the sphere of center $x_s$ and radius $sr$.
This sphere is Haar null, so dominated convergence gives
continuity of $\Theta$ on $(0,1]$. By \eqref{eq:haar-ball}
and the density property of $y$,
\[
 0\le1-\Theta(s)
 \le16\,\frac{m(B_d(y,2sr)\setminus A)}{m(B_d(y,2sr))}
 \longrightarrow0\qquad(s\downarrow0).
\]
Since $\Theta(1)\le1/2$, there exists $s\in(0,1]$ with
$\Theta(s)=1/2$. This proves the claim with $b_y=B_s$.

Apply the $5$-covering lemma to $\{\Lambda b_y\}$ to obtain
a countable pairwise disjoint subfamily $\{\Lambda b_j\}$,
where $b_j=B_d(x_j,r_j)$, such that the balls $5\Lambda b_j$
cover all Haar density points of $A$ in $B$.
By the differentiation theorem and $\eta\ll m$, these balls
cover $A\cap B$ up to an $\eta$-null set.

Since $b_j\subset B$ and $r_j\le r$, we have
$t_{x_j}(r_j)\le t_x(r)$ and $\Lambda b_j\subset(1+\Lambda)B$.
By doubling with respect to $d$, \eqref{eq:unified-cost}
and \eqref{eq:half-H},
\[
 \begin{aligned}
 \eta(A\cap B)
 \lesssim\sum_j\eta(b_j)
 \lesssim t_x(r)\sum_j\mu(b_j)^{3/4}&\lesssim t_x(r)\sum_j\mathcal C(\partial A\cap\Lambda b_j)\\
 &\le t_x(r)\mathcal C(\partial A\cap(1+\Lambda)B).
 \end{aligned}
\]
The last inequality follows from the disjointness of the balls
$\Lambda b_j$ and countable additivity of $\mathcal C$ on
Borel sets. Since taking complements preserves the boundary,
we have proved for every measurable $A$ that
\begin{equation}\label{eq:criterion-d-ball}
 \min\{\eta(A\cap B),\eta(B\setminus A)\}
 \lesssim t_x(r)\mathcal C(\partial A\cap(1+\Lambda)B).
\end{equation}
Finally, let $V=B_D(x,R)$. Choose $r>0$ so that $t_x(r)=R$
and put $B=B_d(x,r)$. Then $V=\widehat B\subset C_1B$ and
$(1+\Lambda)C_1B\subset\lambda' V$ for a uniform $\lambda'\ge1$.
In both cases $t_x(C_1r)\asymp R$. This follows from
\eqref{eq:scale-comparison} in case \textup{(i)}
and is immediate in case \textup{(ii)}.  Applying \eqref{eq:criterion-d-ball} to $C_1B$ gives
\[
 \begin{aligned}
 \min\{\eta(A\cap V),\eta(V\setminus A)\}
 &\le\min\{\eta(A\cap C_1B),\eta(C_1B\setminus A)\}\lesssim R\,\mathcal C(\partial A\cap\lambda' V).
 \end{aligned}
\]
This is \eqref{eq:KL}, so $(\mathbb H^1,D,\eta)$ supports
a weak $(1,1)$-Poincaré inequality.

With $q$, $[w]_{A_q}$ and the doubling and metric comparison
constants fixed, the preceding estimates and
\cite[Theorem~1.1]{KorteLahti2014} show that $c^{-1}$ and
$\Lambda$ in \textup{(iii)} can be chosen in terms of the
Poincaré constant and dilation in either \textup{(i)} or
\textup{(ii)}, and conversely.
\end{proof}

\section{Distance-weight deformations from planar snowflakes}\label{sec:metric-deformations}

In this section we prove Theorem~\ref{thm:deformation}\textup{(i)}.
Fix $1<\beta<2$ and a nonempty closed $\beta$-snowflake set
$E\subset\mathbb R^2$. Write $S=S_E$, $\rho=\rho_E$ and $\mu=\mu_E$.
By \eqref{eq:distance-to-cylinder}, $\rho(p)=\operatorname{dist}_d(p,S)$.
For background on snowflake embeddings and on the characterization
of snowflakes via rectifiability, see \cite{Assouad1983} and
\cite{CaputoCavallucci2026}, respectively.

We first show that the chain inequality \eqref{eq:planar-chain} on $E$
implies the corresponding inequality on $S$. This gives a metric
$\sigma\asymp d^\beta$ on $S$. We then extend the distance functions
of $\sigma$ to $\mathbb H^1$ and use them to construct a metric
comparable to both $D_\mu$ and $d_E$.
Unless otherwise stated, the constants depend only on $\beta$, $C_E$
and the normalization of $d$. For an arbitrary metric
$\delta\asymp D_\mu$, they may also depend on the comparison constant
in \eqref{eq:metric-doubling}.

\subsection{Snowflake geometry of vertical cylinders}\label{subsec:signed-area}

The planar chain inequality controls the horizontal displacement of a
chain in $S$. The central coordinate also depends on the
signed area obtained by joining the last vertex of the
projected chain to the first. We use Young's point-removal argument
\cite[\S5]{Young1936}.

\begin{lemma}\label{lem:signed-area}
Let $z_0,\ldots,z_n\in\mathbb R^2$, where $n\geq1$, and let $a_0,\ldots,a_{n-1}\geq0$.
Suppose that, for some $C_0\geq1$,
\begin{equation}\label{eq:area-subchain-assumption}
 |z_j-z_i|^\beta\leq C_0\sum_{\nu=i}^{j-1}a_\nu
 \qquad(0\leq i<j\leq n).
\end{equation}
Define
\begin{equation}\label{eq:area-definition}
 \mathcal A=\sum_{i=0}^{n-1}
 \omega(z_i-z_0,z_{i+1}-z_i),
 \qquad M=\sum_{i=0}^{n-1}a_i.
\end{equation}
Then
\begin{equation}\label{eq:area-estimate}
 |\mathcal A|\leq C_\beta C_0^{2/\beta}M^{2/\beta},
 \qquad C_\beta=\sum_{j=1}^{\infty}j^{-2/\beta}.
\end{equation}
Here $\mathcal A$ is twice the signed area of the closed polygonal
chain $z_0,\ldots,z_n,z_0$.
\end{lemma}

\begin{proof}
If $n=1$, then $\mathcal A=0$. Suppose that $n\geq2$ and write
\[
 M_{ij}=\sum_{\nu=i}^{j-1}a_\nu
 \qquad(0\leq i<j\leq n).
\]
We remove one interior vertex at a time, always computing $M_{ij}$
along the original chain. If the remaining indices are
$0=i_0<i_1<\cdots<i_k=n$ with $k\geq2$, then
\[
 \sum_{j=1}^{k-1}M_{i_{j-1},i_{j+1}}\leq2M,
\]
since each $a_\nu$ occurs at most twice. Thus we can choose three
consecutive retained indices $a<b<c$ such that
\begin{equation}\label{eq:chosen-deletion-cost}
 M_{ac}=M_{ab}+M_{bc}\leq\frac{2M}{k-1}.
\end{equation}
The contribution of the two edges through $z_b$ differs from that
of the edge joining $z_a$ to $z_c$ by
\[
 \begin{aligned}
 &\omega(z_a-z_0,z_b-z_a)+\omega(z_b-z_0,z_c-z_b){}-\omega(z_a-z_0,z_c-z_a)
 =\omega(z_b-z_a,z_c-z_b).
 \end{aligned}
\]
By \eqref{eq:area-subchain-assumption}, the arithmetic--geometric
mean inequality and \eqref{eq:chosen-deletion-cost},
\begin{equation}\label{eq:vertex-deletion-bound}
 \begin{aligned}
 |\omega(z_b-z_a,z_c-z_b)|
 &\leq |z_b-z_a|\,|z_c-z_b|\leq C_0^{2/\beta}(M_{ab}M_{bc})^{1/\beta}\\
 &\leq C_0^{2/\beta}\left(\frac{M_{ac}}2\right)^{2/\beta}
 \leq C_0^{2/\beta}\left(\frac{M}{k-1}\right)^{2/\beta}.
 \end{aligned}
\end{equation}
The final chain consists of a single edge and has area sum zero.
Summing \eqref{eq:vertex-deletion-bound} for $k=n,n-1,\ldots,2$ gives
\[
 |\mathcal A|\leq C_0^{2/\beta}M^{2/\beta}
 \sum_{j=1}^{n-1}j^{-2/\beta}.
\]
Since $\beta<2$, the series defining $C_\beta$ converges.
This proves \eqref{eq:area-estimate}.
\end{proof}

We now pass from the planar chain inequality to the cylinder.

\begin{proposition}\label{prop:cylinder-chain}
There exists $C_S\geq1$ such that every finite chain
$p_0,\ldots,p_n$ in $S$ satisfies
\begin{equation}\label{eq:cylinder-chain}
 d(p_0,p_n)^\beta
 \leq C_S\sum_{i=0}^{n-1}d(p_i,p_{i+1})^\beta.
\end{equation}
\end{proposition}

\begin{proof}
Write $p_i=(z_i,t_i)$, and set
\[
 d_i=d(p_i,p_{i+1}),
 \qquad M=\sum_{i=0}^{n-1}d_i^\beta.
\]
Since $z_i\in E$ and the projection is $1$-Lipschitz,
\eqref{eq:planar-chain} applied to each projected subchain gives
\begin{equation}\label{eq:cylinder-projected-subchains}
 |z_j-z_i|^\beta
 \leq C_E\sum_{\nu=i}^{j-1}|z_{\nu+1}-z_\nu|^\beta
 \leq C_E\sum_{\nu=i}^{j-1}d_\nu^\beta
 \qquad(0\leq i<j\leq n).
\end{equation}
Let $\mathcal A$ be as in \eqref{eq:area-definition} for the projected
chain. Lemma~\ref{lem:signed-area} with $a_i=d_i^\beta$ gives
\begin{equation}\label{eq:cylinder-area-bound}
 |\mathcal A|\leq C_\beta C_E^{2/\beta}M^{2/\beta}.
\end{equation}
Write $p_0^{-1}p_n=(z_n-z_0,H)$. The successive increments are
\begin{equation}\label{eq:cylinder-increments}
 p_i^{-1}p_{i+1}=(z_{i+1}-z_i,h_i),
 \qquad
 h_i=t_{i+1}-t_i-\tfrac12\omega(z_i,z_{i+1}).
\end{equation}
By bilinearity and skew-symmetry of $\omega$,
\[
 \mathcal A=\sum_{i=0}^{n-1}\omega(z_i,z_{i+1})-\omega(z_0,z_n).
\]
Summing the identities for $h_i$ in \eqref{eq:cylinder-increments}
therefore gives
\[
 H=t_n-t_0-\tfrac12\omega(z_0,z_n)
  =\sum_{i=0}^{n-1}h_i+\tfrac12\mathcal A.
\]
By \eqref{eq:two-point-gauge} and $\|(d_i)\|_2\leq\|(d_i)\|_\beta$,
\begin{equation}\label{eq:central-increment-bound}
 \sum_{i=0}^{n-1}|h_i|\lesssim\sum_{i=0}^{n-1}d_i^2
 \le \left(\sum_{i=0}^{n-1}d_i^\beta\right)^{2/\beta}=M^{2/\beta}.
\end{equation}
Combining this estimate with \eqref{eq:cylinder-area-bound} yields
$|H|\lesssim M^{2/\beta}$. Using \eqref{eq:gauge} and
\eqref{eq:cylinder-projected-subchains} with $i=0$ and $j=n$, we obtain
\[
 d(p_0,p_n)
 =d(0,(z_n-z_0,H))
 \lesssim |z_n-z_0|+|H|^{1/2}
 \lesssim M^{1/\beta}.
\]
Raising this estimate to the power $\beta$ proves \eqref{eq:cylinder-chain}.
\end{proof}

For $a,b\in S$, define the chain metric
\[
 \sigma(a,b)=
 \inf_{\substack{n\geq1,\ q_0=a,\ q_n=b\\q_0,\ldots,q_n\in S}}
 \sum_{i=0}^{n-1}d(q_i,q_{i+1})^\beta.
\]
By Proposition~\ref{prop:cylinder-chain} and the chain criterion
\eqref{eq:abstract-chain}--\eqref{eq:chain-metric}, $\sigma$ is a metric on $S$ with
\begin{equation}\label{eq:sigma-comparison}
 C_S^{-1}d(a,b)^\beta
 \leq\sigma(a,b)
 \leq d(a,b)^\beta
 \qquad(a,b\in S).
\end{equation}
For $a,a',b,b'\in S$, the triangle inequality gives
\begin{equation}\label{eq:sigma-continuity}
 |\sigma(a,b)-\sigma(a',b')|
 \leq\sigma(a,a')+\sigma(b,b')
 \leq d(a,a')^\beta+d(b,b')^\beta.
\end{equation}

\subsection{Extension of distance functions and the chain metric}\label{subsec:distance-function-extension}

For $p,q\in\mathbb H^1$, put
\begin{equation}\label{eq:ambient-cost}
 W(p,q)=d(p,q)
 \bigl(\rho(p)+\rho(q)+d(p,q)\bigr)^{\beta-1}.
\end{equation}
On $S\times S$, we have $W=d^\beta\asymp\sigma$.
To control chains that leave $S$, we extend each function
$\sigma(a,\cdot)$ to $\mathbb H^1$ so that the difference between
its values at $p$ and $q$ is bounded in absolute value by $C W(p,q)$.

\begin{lemma}\label{lem:distance-function-extension}
For $a\in S$, define
\begin{equation}\label{eq:distance-function-extension}
 f_a(p)=\inf_{b\in S}
 \bigl\{\sigma(a,b)+4d(p,b)^\beta\bigr\},
 \qquad p\in\mathbb H^1.
\end{equation}
Then $f_a$ agrees with $\sigma(a,\cdot)$ on $S$, and for all
$p\in\mathbb H^1$,
\begin{equation}\label{eq:extension-growth}
 2^{1-\beta}C_S^{-1}d(p,a)^\beta
 \leq f_a(p)\leq4d(p,a)^\beta.
\end{equation}
The infimum in \eqref{eq:distance-function-extension} is attained,
and every minimizer $b$ satisfies
\begin{equation}\label{eq:extension-minimizer-control}
 d(p,b)\leq C\rho(p).
\end{equation}
Finally, for all $p,q\in\mathbb H^1$,
\begin{equation}\label{eq:extension-cost-control}
 |f_a(p)-f_a(q)|\leq C W(p,q).
\end{equation}
The constant $C$ is independent of $a$, $p$, $q$ and the minimizer.
\end{lemma}

\begin{proof}
If $p\in S$, then for every $b\in S$,
\[
 \sigma(a,b)+4d(p,b)^\beta
 \geq\sigma(a,b)+\sigma(b,p)
 \geq\sigma(a,p),
\]
with equality at $b=p$. This proves the extension property.

For arbitrary $p\in\mathbb H^1$, taking $b=a$ gives the upper
bound in \eqref{eq:extension-growth}. For the lower bound, use
\eqref{eq:sigma-comparison} and the triangle inequality to obtain
\[
 \begin{aligned}
 \sigma(a,b)+4d(p,b)^\beta
 &\geq C_S^{-1}\bigl(d(a,b)^\beta+d(p,b)^\beta\bigr)\geq 2^{1-\beta}C_S^{-1}d(p,a)^\beta.
 \end{aligned}
\]
By \eqref{eq:sigma-continuity}, the function minimized in
\eqref{eq:distance-function-extension} is continuous in $b$.
Its sublevel sets are compact since $S$ is closed, $d$ is proper
and the function is bounded below by $4d(p,b)^\beta$.
Thus the infimum is attained. Fix a minimizer $b$ and choose $b_0\in S$
with
$d(p,b_0)=\rho(p)$. Comparing $b$ with $b_0$ gives
\[
 \begin{aligned}
 4d(p,b)^\beta
 \leq\sigma(a,b_0)-\sigma(a,b)+4\rho(p)^\beta&\leq\sigma(b,b_0)+4\rho(p)^\beta\\
 &\leq\bigl(d(p,b)+\rho(p)\bigr)^\beta+4\rho(p)^\beta.
 \end{aligned}
\]
It follows that
\[
 (4-2^{\beta-1})d(p,b)^\beta
 \leq(4+2^{\beta-1})\rho(p)^\beta.
\]
Since $4>2^{\beta-1}$, this proves \eqref{eq:extension-minimizer-control}.

Set $r=d(p,q)$. Using the same $b$ as a competitor for $f_a(q)$,
we obtain from the mean value theorem and
\eqref{eq:extension-minimizer-control} that
\[
 \begin{aligned}
 f_a(q)-f_a(p)
 \leq4\bigl(d(q,b)^\beta-d(p,b)^\beta\bigr)&\leq4\beta r\bigl(d(p,b)+r\bigr)^{\beta-1}\\
 &\leq Cr\bigl(\rho(p)+r\bigr)^{\beta-1}\leq C W(p,q).
 \end{aligned}
\]
Interchanging $p$ and $q$ proves \eqref{eq:extension-cost-control}.
\end{proof}

We now define the chain distance on $\mathbb H^1$ associated with $W$ by
\begin{equation}\label{eq:ambient-chain-definition}
 d_*(p,q)=\inf\left\{
 \sum_{i=0}^{n-1}W(p_i,p_{i+1}):
 n\geq1,\ p_0=p,\ p_n=q,\ p_i\in\mathbb H^1
 \right\}.
\end{equation}

\begin{proposition}\label{prop:ambient-chain-metric}
The function $d_*$ is a metric on $\mathbb H^1$, and there is $c>0$ such that
\begin{equation}\label{eq:ambient-chain-comparison}
 cW(p,q)\leq d_*(p,q)\leq W(p,q)
 \qquad(p,q\in\mathbb H^1).
\end{equation}
In particular, writing $r=d(p,q)$, we have
\begin{equation}\label{eq:ambient-scale-comparison}
 d_*(p,q)\asymp r\bigl(\rho(p)+r\bigr)^{\beta-1}.
\end{equation}
The metrics $d_*$ and $d$ induce the same topology.
\end{proposition}

\begin{proof}
Fix $p\ne q$ and put $r=d(p,q)$ and $h=\rho(p)$. Let
$p_0=p,\ldots,p_n=q$ be any chain in $\mathbb H^1$ and write
\[
 L=\sum_{i=0}^{n-1}W(p_i,p_{i+1}).
\]
Since $W$ is symmetric and vanishes exactly on the diagonal,
the chain criterion \eqref{eq:abstract-chain}--\eqref{eq:chain-metric}
reduces \eqref{eq:ambient-chain-comparison} to proving $W(p,q)\lesssim L$.

We first claim that
\begin{equation}\label{eq:ambient-prefix-lower-bound}
 L\geq(h/2)^{\beta-1}\min\{r,h/2\}.
\end{equation}
This is immediate if $h=0$. Otherwise, let $k$ be the first index
for which $d(p,p_k)\geq\min\{r,h/2\}$. Such an index exists since
$d(p,p_n)=r$. For $0\leq i<k$, we have $d(p,p_i)<h/2$ and hence
$\rho(p_i)\geq h/2$. It follows that
\[
 L\geq(h/2)^{\beta-1}\sum_{i=0}^{k-1}d(p_i,p_{i+1})
 \geq(h/2)^{\beta-1}d(p,p_k),
\]
which proves \eqref{eq:ambient-prefix-lower-bound}.

Since $\rho(q)\leq\rho(p)+r$,
\begin{equation}\label{eq:W-one-sided}
 r\bigl(\rho(p)+r\bigr)^{\beta-1}
 \leq W(p,q)
 \leq2^{\beta-1}r\bigl(\rho(p)+r\bigr)^{\beta-1}.
\end{equation}
If $r\leq h/2$, these two estimates give
$W(p,q)\lesssim rh^{\beta-1}\lesssim L$.

Suppose now that $r>h/2$. By \eqref{eq:ambient-prefix-lower-bound},
$h^\beta\lesssim L$. Choose $a\in S$ with $d(p,a)=h$.
Summing the increments of $f_a$ along the chain and using
\eqref{eq:extension-growth} and \eqref{eq:extension-cost-control},
we obtain
\[
 \begin{aligned}
 d(q,a)^\beta
 &\lesssim f_a(q)
 \leq f_a(p)+\sum_{i=0}^{n-1}|f_a(p_{i+1})-f_a(p_i)|\leq 4h^\beta+CL\lesssim L.
 \end{aligned}
\]
Since $h<2r$, \eqref{eq:W-one-sided} gives
\[
 W(p,q)\lesssim r^\beta
 \lesssim h^\beta+d(q,a)^\beta\lesssim L.
\]
This proves \eqref{eq:ambient-chain-comparison} in both cases.
Combining \eqref{eq:ambient-chain-comparison} with
\eqref{eq:W-one-sided} gives \eqref{eq:ambient-scale-comparison}.
For fixed $p$, the function $r\mapsto r(\rho(p)+r)^{\beta-1}$
is continuous, strictly increasing and vanishes at zero.
Thus $d_*$ and $d$ induce the same topology.
\end{proof}

\subsection{Metric doubling and the weighted length distance}\label{subsec:weighted-balls}

Following the Euclidean construction of Semmes \cite{Semmes1996N},
we deduce a porosity estimate for $S$ from the chain inequality
\eqref{eq:cylinder-chain}. This estimate will give the lower bound
for the $\mu$-measure of a $d$-ball.

\begin{lemma}\label{lem:uniform-porosity}
There exists $\vartheta\in(0,1/4)$, depending only on $\beta$, $C_E$ and the
normalization of $d$, such that every ball $B_d(p,r)$, $r>0$, contains a ball
$B_d(q,\vartheta r)$ satisfying
\begin{equation}\label{eq:porous-subball}
 \rho(x)\geq\vartheta r
 \qquad\text{for all }x\in B_d(q,\vartheta r).
\end{equation}
\end{lemma}

\begin{proof}
Since $\beta>1$, we can choose an integer $N\geq2$ such that
\[
 C_SN^{1-\beta}<4^{-\beta},
\]
where $C_S$ is the constant in \eqref{eq:cylinder-chain}.
Set $\vartheta=(8N)^{-1}$. Fix a unit vector $e\in\mathbb R^2$. The horizontal
segment
\[
 \gamma(s)=p(se,0),\qquad 0\leq s\leq r/2,
\]
is an isometric embedding, since the length of each subsegment equals the distance
between its projected endpoints. Let $q_j=\gamma(jr/(2N))$ for $0\le j\le N$.

If $\rho(q_j)<r/(4N)$ for all $j$, choose $a_j\in S$ with $d(q_j,a_j)=\rho(q_j)$. Then
\[
 d(a_0,a_N)>\frac r2-\frac{r}{2N}\geq\frac r4,
 \qquad
 d(a_j,a_{j+1})<\frac rN.
\]
The cylinder chain estimate would imply
\[
 4^{-\beta}r^\beta
 < C_SN\left(\frac rN\right)^\beta
 =C_SN^{1-\beta}r^\beta,
\]
contrary to the choice of $N$. Thus $\rho(q)\ge2\vartheta r$ for some $q=q_j$. Since
$d(p,q)\le r/2$ and $\rho$ is $1$-Lipschitz, $B_d(q,\vartheta r)\subset B_d(p,r)$ and
\eqref{eq:porous-subball} holds.
\end{proof}

The density $\rho^{\,4(\beta-1)}$ is continuous and locally bounded, so $\mu$ is a
locally finite Borel regular measure.

\begin{proposition}\label{prop:weighted-ball-growth}
For every $p\in\mathbb H^1$ and $r>0$,
\begin{equation}\label{eq:weighted-ball-growth}
 \mu(B_d(p,r))
 =\mu(\overline B_d(p,r))
 \asymp r^4\bigl(\rho(p)+r\bigr)^{4(\beta-1)}.
\end{equation}
Consequently, $\mu$ is doubling and
\begin{equation}\label{eq:measure-distance-comparison}
 D_\mu(p,q)\asymp W(p,q)\asymp d_*(p,q).
\end{equation}
\end{proposition}

\begin{proof}
By \eqref{eq:haar-ball}, every $d$-sphere is Haar null.
Since $\mu\ll m$, the open and closed balls have the same
$\mu$-measure. The bound $\rho\leq\rho(p)+r$ on $B_d(p,r)$ gives
\[
 \mu(B_d(p,r))
 \leq c_d r^4\bigl(\rho(p)+r\bigr)^{4(\beta-1)}.
\]
For the lower bound, suppose first that $\rho(p)\geq2r$.
Then $\rho(x)\geq\rho(p)/2\geq(\rho(p)+r)/3$ throughout $B_d(p,r)$,
so the claim follows from \eqref{eq:haar-ball}.
If $\rho(p)<2r$, Lemma~\ref{lem:uniform-porosity} gives a subball
$B_d(q,\vartheta r)$ on which $\rho\geq\vartheta r$. Thus
\[
 \begin{aligned}
 \mu(B_d(p,r))
 &\geq(\vartheta r)^{4(\beta-1)}m(B_d(q,\vartheta r))=c_d\vartheta^{4\beta}r^{4\beta}
 \gtrsim r^4\bigl(\rho(p)+r\bigr)^{4(\beta-1)}.
 \end{aligned}
\]
This proves \eqref{eq:weighted-ball-growth}, which also implies
that $\mu$ is doubling.

For $p\ne q$, set $r=d(p,q)$. The union of the two closed balls in
\eqref{eq:Dmu} contains $B_d(p,r)$ and lies in $\overline B_d(p,2r)$.
By doubling and \eqref{eq:weighted-ball-growth},
\[
 D_\mu(p,q)\asymp\mu(B_d(p,r))^{1/4}
 \asymp r\bigl(\rho(p)+r\bigr)^{\beta-1}.
\]
Now \eqref{eq:measure-distance-comparison} follows from
\eqref{eq:W-one-sided} and Proposition~\ref{prop:ambient-chain-metric}.
\end{proof}

It remains to compare the chain metric $d_*$ with the weighted
length distance $d_E$.

\Needspace{6\baselineskip}
\begin{lemma}\label{lem:length}
The function $d_E$ in \eqref{eq:weighted-length-distance} is a length metric. For all
$p,q\in\mathbb H^1$,
\begin{equation}\label{eq:weighted-length-comparison}
 2^{1-\beta}d_*(p,q)
 \leq d_E(p,q)
 \leq d_*(p,q).
\end{equation}
\end{lemma}

\begin{proof}
Reversing and concatenating curves give symmetry and the triangle inequality for $d_E$.
A $d$-geodesic from $p$ to $q$ has length $r=d(p,q)$ and satisfies $\rho\le\rho(p)+r$
throughout. Thus
\[
 d_E(p,q)
 \le r\bigl(\rho(p)+r\bigr)^{\beta-1}\le W(p,q).
\]
Summing along a chain and taking the infimum yields $d_E\le d_*$.

For the reverse inequality, let $\gamma:[0,L]\to\mathbb H^1$
be a $d$-rectifiable curve from $p$ to $q$, parametrized by
$d$-arc length. We may assume that $L>0$. For $n\geq1$, put
$\Delta=L/n$ and $s_i=i\Delta$. Since
$d(\gamma(s_i),\gamma(s_{i+1}))\leq\Delta$, we have
\begin{equation}\label{eq:arclength-chain-sum}
 \begin{aligned}
 d_*(p,q)
 &\leq\sum_{i=0}^{n-1} W\bigl(\gamma(s_i),\gamma(s_{i+1})\bigr)\leq\sum_{i=0}^{n-1}\Delta
 \bigl(\rho(\gamma(s_i))+\rho(\gamma(s_{i+1}))+\Delta\bigr)^{\beta-1}.
 \end{aligned}
\end{equation}
For $s_i\leq s\leq s_{i+1}$, the $1$-Lipschitz property of
$\rho\circ\gamma$ gives
\[
 \rho(\gamma(s_i))+\rho(\gamma(s_{i+1}))+\Delta
 \leq 2\rho(\gamma(s))+2\Delta.
\]
Raising both sides to the power $\beta-1$, integrating over
$[s_i,s_{i+1}]$ and summing over $i$, we obtain from
\eqref{eq:arclength-chain-sum} that
\[
 d_*(p,q)\leq 2^{\beta-1}
 \int_0^L\bigl(\rho(\gamma(s))+\Delta\bigr)^{\beta-1}\,ds.
\]
Letting $n\to\infty$ and using uniform convergence on $[0,L]$ gives
\[
 d_*(p,q)\leq 2^{\beta-1}\int_\gamma\rho^{\,\beta-1}\,ds_d.
\]
Taking the infimum over $\gamma$ proves
\eqref{eq:weighted-length-comparison}. In particular, $d_E$ is a metric.

By \eqref{eq:weighted-length-comparison} and
Proposition~\ref{prop:ambient-chain-metric}, $d_E$ and $d$ induce
the same topology. Given $\varepsilon>0$, choose a $d$-rectifiable
curve $\gamma$ from $p$ to $q$ whose weighted length is less than
$d_E(p,q)+\varepsilon$. Applying \eqref{eq:weighted-length-distance}
to each subarc of a partition and taking the supremum over
partitions gives
\[
 d_E(p,q)\leq\operatorname{length}_{d_E}(\gamma)
 \leq\int_\gamma\rho^{\,\beta-1}\,ds_d
 <d_E(p,q)+\varepsilon.
\]
Thus $d_E$ is a length metric.
\end{proof}

\begin{proof}[Proof of Theorem~\ref{thm:deformation}\textup{(i)}]
By Proposition~\ref{prop:weighted-ball-growth}, $\mu$ is doubling
and $D_\mu$ is comparable to the metric $d_*$. Thus $\mu$ is
metric doubling. Combining \eqref{eq:measure-distance-comparison}
with Lemma~\ref{lem:length} gives
\[
 d_E(p,q)\asymp d_*(p,q)\asymp D_\mu(p,q)\asymp W(p,q),
\]
which proves \eqref{eq:main-distance}.

Fix a metric $\delta\asymp D_\mu$.
By Lemma~\ref{lem:costs}\textup{(iii)},
$(\mathbb H^1,\delta)$ is proper.
Set
\[
 \Phi_p(r)=r\bigl(\rho(p)+r\bigr)^{\beta-1},
 \qquad p\in\mathbb H^1,\quad r\geq0.
\]
By \eqref{eq:measure-distance-comparison} and \eqref{eq:W-one-sided},
there exists $A\geq1$ such that
\begin{equation}\label{eq:radial-metric-comparison}
 A^{-1}\Phi_p(d(p,q))
 \leq\delta(p,q)
 \leq A\Phi_p(d(p,q)).
\end{equation}
Each $\Phi_p$ is a continuous strictly increasing bijection of $[0,\infty)$ onto itself.
Hence $d$ and $\delta$ induce the same topology. Since $\Phi_p(r)\ge r^\beta$,
\eqref{eq:radial-metric-comparison} also gives
\begin{equation}\label{eq:deformed-distance-lower}
 \delta(p,q)\geq A^{-1}d(p,q)^\beta.
\end{equation}

For all $r,a>0$, the definition of $\Phi_p$ gives
\begin{equation}\label{eq:Phi-scaling-bounds}
 \min\{a,a^\beta\}\Phi_p(r)
 \leq\Phi_p(ar)
 \leq\max\{a,a^\beta\}\Phi_p(r).
\end{equation}
Given $R>0$, let $r>0$ be the unique solution of $\Phi_p(r)=R$.
Combining \eqref{eq:radial-metric-comparison} and \eqref{eq:Phi-scaling-bounds} gives
\begin{equation}\label{eq:deformed-ball-inclusions}
 B_d\!\left(p,\frac{r}{2A}\right)
 \subset B_\delta(p,R)
 \subset B_d(p,2Ar).
\end{equation}
Applying \eqref{eq:weighted-ball-growth} to the outer and inner balls and using
\eqref{eq:Phi-scaling-bounds} gives
\begin{equation}\label{eq:deformed-ahlfors}
 \mu(B_\delta(p,R))\asymp\Phi_p(r)^4=R^4
 \qquad(p\in\mathbb H^1,\ R>0).
\end{equation}
Thus $(\mathbb H^1,\delta,\mu)$ is Ahlfors $4$-regular and $\mu\asymp\mathcal
H_\delta^4$ by Section~\ref{subsec:metric-measure}.

Finally, for distinct $p,a,b$, let $t=d(p,a)/d(p,b)$. By
\eqref{eq:radial-metric-comparison} and \eqref{eq:Phi-scaling-bounds},
\[
 \frac{\delta(p,a)}{\delta(p,b)}
 \leq A^2\frac{\Phi_p(t\,d(p,b))}{\Phi_p(d(p,b))}
 \leq A^2\max\{t,t^\beta\}.
\]
Thus the identity from $(\mathbb H^1,d)$ to $(\mathbb H^1,\delta)$
is quasisymmetric with control function
\begin{equation}\label{eq:explicit-quasisymmetry}
 \eta(t)=A^2\max\{t,t^\beta\},\qquad t\geq0.
\end{equation}
For $\delta=d_E$, \eqref{eq:ambient-chain-comparison} and
\eqref{eq:weighted-length-comparison} show that $A$ depends only on
$\beta$, $C_E$ and the normalization of $d$.
\end{proof}

\section{The chain characterization of endpoint preservation}\label{sec:planar-test}

In this section we prove Theorem~\ref{thm:deformation}\textup{(ii)}.
Let $E$ and $\beta$ be as in Section~\ref{sec:metric-deformations}
and write $\rho(z,t)=\rho(z)=\operatorname{dist}(z,E)$.
By Theorems~\ref{thm:criterion} and~\ref{thm:deformation}\textup{(i)}, it suffices to characterize the
weak $(1,1)$-Poincaré inequality on $\mathbb H^1$ with the original
metric $d$ and the measure $\rho^{3(\beta-1)}\,dm$.

We consider more generally the measures
\[
 d\alpha_b(z)=\rho(z)^b\,dz,\qquad
 d\sigma_b(z,t)=\rho(z)^b\,dm(z,t)=d\alpha_b(z)\,dt,
 \qquad b>0.
\]
For $x=(z,t)$ and $r>0$, we have
\begin{equation}\label{eq:lift-ball-mass}
 \alpha_b(D(z,r))\asymp r^2(\rho(z)+r)^b,\qquad
 \sigma_b(B_d(x,r))\asymp r^4(\rho(z)+r)^b.
\end{equation}
Indeed, $\pi(B_d(x,r))=D(z,r)$ by horizontal lifting of radial
segments. Thus the ball in Lemma~\ref{lem:uniform-porosity}
projects onto a disk of radius $\vartheta r$ contained in $D(z,r)$
on which $\rho\geq\vartheta r$. If $\rho(z)<2r$, the subball
and its projection give the lower bounds in \eqref{eq:lift-ball-mass}.
If $\rho(z)\geq2r$,
then $\rho\geq\rho(z)/2$ throughout $D(z,r)$ and $B_d(x,r)$.
The upper bounds follow from $\rho\leq\rho(z)+r$ on both sets.
In particular, $\alpha_b$ and $\sigma_b$ are doubling.
The existence of such a subdisk in every disk also implies
$\mathcal L^2(E)=0$ by the Lebesgue density theorem.

\Needspace{13\baselineskip}
\begin{proposition}\label{prop:weighted-lift}
For every $b>0$, the following conditions are equivalent.
\begin{enumerate}
\item $(\mathbb H^1,d,\sigma_b)$ supports a weak $(1,1)$-Poincaré inequality.
\item $(\mathbb R^2,|\cdot|,\alpha_b)$ supports a weak $(1,1)$-Poincaré inequality.
\item There exists $C\geq1$ such that every finite chain
$z_0,\ldots,z_n$ in $E$ satisfies
\[
 |z_n-z_0|^{1+b}\leq C\sum_{i=0}^{n-1}|z_{i+1}-z_i|^{1+b}.
\]
\end{enumerate}
\end{proposition}

The equivalences are quantitative, with constants depending
only on $b$, the porosity constant $\vartheta$, the
normalization of $d$, and the constants in the respective
hypotheses.

\subsection{Projection and the planar chain condition}

\begin{proof}[Proof of Proposition~\ref{prop:weighted-lift},
first part]
We first prove
$\textup{(i)}\Rightarrow\textup{(ii)}$
and
$\textup{(ii)}\Leftrightarrow\textup{(iii)}$.

\smallskip
\noindent
\textup{(i)} $\Rightarrow$ \textup{(ii)}.
Let $f$ be a compactly supported Lipschitz function on $\mathbb R^2$
and set $u=f\circ\pi$. Since $\pi$ is $1$-Lipschitz,
$\operatorname{Lip}_d u\leq(\operatorname{Lip}f)\circ\pi$.
Thus $(\operatorname{Lip}f)\circ\pi$ is an upper gradient of $u$.

Fix $D=D(z_0,r)$ and $x_0=(z_0,t_0)$. For $s>0$, let
\[
 \mathcal Q_{x_0}(s)=x_0\bigl(D(0,s)\times(-s^2,s^2)\bigr).
\]
If $\lambda$ is the dilation in \textup{(i)}, then
\eqref{eq:two-point-gauge} gives constants $C,C'\geq1$ such that
\[
 \mathcal Q_{x_0}(r)\subset B_d(x_0,Cr)=B,
 \qquad \lambda B\subset\mathcal Q_{x_0}(C'r).
\]
Every vertical fiber of $\mathcal Q_{x_0}(s)$ over $D(z_0,s)$
has length $2s^2$. With $c=u_{B,\sigma_b}$, Fubini's theorem
and \eqref{eq:poincare-integral} give
\[
 \begin{aligned}
 2r^2\int_D|f-c|\,d\alpha_b
 &\leq\int_B|u-c|\,d\sigma_b\lesssim r\int_{\lambda B}(\operatorname{Lip}f)\circ\pi\,d\sigma_b
 \lesssim r^3\int_{C'D}\operatorname{Lip}f\,d\alpha_b.
 \end{aligned}
\]
Dividing by $2r^2$ and replacing $c$ by $f_{D,\alpha_b}$ at a
cost of at most a factor of two gives the planar integral inequality.
The Lipschitz test in Section~\ref{subsec:endpoint-characterizations}
now yields \textup{(ii)}.

\smallskip
\noindent
\textup{(ii)} $\Rightarrow$ \textup{(iii)}.
Let $z_0,\ldots,z_n\in E$ and suppose that $L=|z_n-z_0|>0$.
Choose coordinates so that $z_0=(0,0)$ and $z_n=(L,0)$.
Let $P$ be the polygonal path through the vertices in the given
order, and write $\ell_i=|z_{i+1}-z_i|$. We will find a disk of
radius comparable to $L$ on which \eqref{eq:KL} gives a lower
bound for the cost of covering $P$.

Let $y_{\min}$ and $y_{\max}$ be the minimum and maximum
heights of $P$, and let $\Gamma$ be the closed polygonal
path obtained by following $P$ from $z_0$ to $z_n$ and
then joining $z_n$ successively to $(L,y_{\min}-3L)$,
$(0,y_{\min}-3L)$ and $z_0$.
Define
\[
 A=\{z\in\mathbb R^2\setminus\Gamma:
       \operatorname{ind}(\Gamma,z)\ \text{is odd}\}.
\]
Since the winding number is locally constant on
$\mathbb R^2\setminus\Gamma$, the set $A$ is open and
$\partial A\subset\Gamma$.

Let $\lambda$ be the dilation in \eqref{eq:KL} for $\alpha_b$.
Set $r=L/(4\lambda)$ and consider the disks
\[
 D_h=D((L/2,h),r),\qquad y_{\min}-L\leq h\leq y_{\max}+L.
\]
Since $\lambda r=L/4$, each $\lambda D_h$ misses all three added
segments. At the lowest position, the downward ray from each point
of $D_h$ crosses the bottom segment exactly once and meets no
other segment. Thus $D_{y_{\min}-L}\subset A$. At the highest position,
the upward ray misses the entire path, so $D_{y_{\max}+L}\cap A=\varnothing$.
Since circles are $\alpha_b$-null, dominated convergence shows that
$h\mapsto\alpha_b(D_h\cap A)/\alpha_b(D_h)$ is continuous.
Hence some disk $D=D_h$ satisfies $\alpha_b(D\cap A)=\alpha_b(D)/2$.

For this disk, $\partial A\cap\lambda D\subset P$. Writing
$\mathcal C_b=\mathcal C_{|\cdot|,\alpha_b}$, we obtain from
\eqref{eq:lift-ball-mass} and \eqref{eq:KL} that
\[
 r^{1+b}\lesssim\frac{\alpha_b(D)}{r}
 \lesssim\mathcal C_b(\partial A\cap\lambda D)
 \leq\sum_{i=0}^{n-1}\mathcal C_b([z_i,z_{i+1}]).
\]
Fix $\epsilon>0$. Each segment $[z_i,z_{i+1}]$ can be covered by
at most $2+2\ell_i/\epsilon$ disks of radius $\epsilon/2$ centered
on the segment. On each such disk, $\rho\leq\ell_i+\epsilon/2$
since $z_i\in E$. The total cost in \eqref{eq:codim-one} is at most
\[
 \left(2+\frac{2\ell_i}{\epsilon}\right)
 \frac{\pi(\epsilon/2)^2(\ell_i+\epsilon/2)^b}{\epsilon/2}
 \lesssim(\ell_i+\epsilon)^{1+b}.
\]
Letting $\epsilon\downarrow0$ gives
$\mathcal C_b([z_i,z_{i+1}])\lesssim\ell_i^{1+b}$.
Summing over $i$ and using $L=4\lambda r$ proves \textup{(iii)}.

\smallskip
\noindent
\textup{(iii)} $\Rightarrow$ \textup{(ii)}.
By the chain criterion \eqref{eq:abstract-chain}--\eqref{eq:chain-metric},
\textup{(iii)} implies that $|x-y|^{1+b}$ is comparable to a metric
on $E$. Hence $E$ is a snowflake of order $1+b$ in the sense of
Semmes \cite[Definition~6.1]{Semmes1996N}. Applying
\cite[Theorem~6.3]{Semmes1996N} in dimension two, we conclude that
$\rho^{2b}$ is a strong $A_\infty$ weight. By Björn's theorem
\cite[Theorem~1]{Bjorn2001} with $n=2$ and $p=1$, its square root
$\rho^b$ is $1$-admissible.

Thus the planar Poincaré inequality holds for Lipschitz functions
$f$ with $|\nabla f|$ on the right-hand side. Since
$|\nabla f|\leq\operatorname{Lip}f$ almost everywhere and
$\alpha_b\ll\mathcal L^2$, the Lipschitz test in
Section~\ref{subsec:endpoint-characterizations} gives \textup{(ii)}.
\end{proof}

\subsection{Short planar curves and their horizontal lifts}

It remains to prove \textup{(ii)}~$\Rightarrow$~\textup{(i)} in
Proposition~\ref{prop:weighted-lift}. To control the change in height along a horizontal lift,
we need planar curves of controlled length.
The following lemma provides such curves while also
controlling the integral of a prescribed function.

\begin{lemma}\label{lem:short-curve}
Let $\alpha$ be a doubling measure on $\mathbb R^2$ supporting
a weak $(1,1)$-Poincaré inequality. There exist $C,L_0,L_1\geq1$,
depending only on the doubling and Poincaré constants, with the
following property. For every disk $D=D(z_0,r)$ and every bounded
nonnegative Borel function $H$ on $\mathbb R^2$, there is a
nonnegative Borel function $T$ on $D$ such that
\begin{align}
 \fint_D T\,d\alpha
 &\leq Cr\fint_{L_1D}H\,d\alpha,\label{eq:cost-average}\\
 \inf_{\substack{\gamma:x\to y\\ \ell(\gamma)\leq L_0r}}
       \int_\gamma H\,ds
 &\leq C\bigl(T(x)+T(y)\bigr)
 \qquad(x,y\in D).\label{eq:cost-path}
\end{align}
The infimum is over rectifiable planar curves, and $\ell$ denotes
Euclidean length.
\end{lemma}

\begin{proof}
Let $\lambda$ be the dilation in the planar Poincaré inequality.
Set $L_1=2\lambda$, $s_j=2^{-j}r$ and $D_j(v)=D(v,s_j)$
for $j\geq0$. For $x\in D$, define
\[
 T(x)=r\fint_{L_1D}H\,d\alpha+
 \sum_{j=0}^{\infty}s_j\fint_{\lambda D_j(x)}H\,d\alpha.
\]
The averages are Borel functions of $x$ by Tonelli's theorem,
and $T$ is finite since $H$ is bounded and $\sum_j s_j=2r$.
If $x\in D$ and $v\in\lambda D_j(x)$, then $v\in L_1D$ and
$\alpha(\lambda D_j(x))\asymp\alpha(\lambda D_j(v))$ by doubling.
Consequently,
\[
 \begin{aligned}
 \int_D\left(\fint_{\lambda D_j(x)}H(v)\,d\alpha(v)\right)d\alpha(x)
 &\lesssim\int_{L_1D}H(v)
 \frac{\alpha(D\cap\lambda D_j(v))}{\alpha(\lambda D_j(v))}\,d\alpha(v)\leq\int_{L_1D}H\,d\alpha.
 \end{aligned}
\]
Multiplying by $s_j$, summing over $j$ and using
$\alpha(L_1D)\asymp\alpha(D)$ proves \eqref{eq:cost-average}.

Fix $x,y\in D$. To control the length of the curves, we add a
constant $a>0$ to $H$ and define
\[
 F(v)=\inf_{\gamma:x\to v}\int_\gamma(H+a)\,ds.
\]
Concatenating curves shows that $H+a$ is an upper gradient of $F$.
In particular, comparison along straight segments shows that $F$
is Lipschitz with constant at most $\sup H+a$.

For $v=x,y$, doubling and the planar Poincaré inequality give
\[
 |F_{D_j(v),\alpha}-F_{D_{j+1}(v),\alpha}|
 \lesssim s_j\fint_{\lambda D_j(v)}(H+a)\,d\alpha.
\]
Since $D_0(v)\subset 2D$ and $\alpha(D_0(v))\asymp\alpha(2D)$,
the same argument on $2D$ gives
\[
 |F_{D_0(v),\alpha}-F_{2D,\alpha}|
 \lesssim r\fint_{L_1D}(H+a)\,d\alpha.
\]
By continuity, $F_{D_j(v),\alpha}\to F(v)$. Telescoping the
averages at $x$ and $y$ and using $F(x)=0$, we obtain
\[
 F(y)\leq C_1\bigl(T(x)+T(y)+ar\bigr),
\]
where $C_1$ is independent of $a$.

Given $\epsilon>0$, choose $a$ so that $ar=T(x)+T(y)+\epsilon$.
There is a curve $\gamma$ from $x$ to $y$ such that
\[
 a\ell(\gamma)+\int_\gamma H\,ds
 \leq F(y)+\epsilon\leq(2C_1+1)ar.
\]
Thus, with $L_0=2C_1+1$, we have both $\ell(\gamma)\leq L_0r$
and $\int_\gamma H\,ds\leq L_0(T(x)+T(y)+\epsilon)$.
Taking the infimum over curves of length at most $L_0r$ and
letting $\epsilon\downarrow0$ proves \eqref{eq:cost-path}.
\end{proof}

\begin{proof}[Completion of the proof of
Proposition~\ref{prop:weighted-lift}]
Write $\alpha=\alpha_b$ and $\sigma=\sigma_b$. By the Lipschitz
test in Section~\ref{subsec:endpoint-characterizations}, it suffices
to consider a compactly supported $d$-Lipschitz function $u$ and
$g=\operatorname{Lip}_d u$. By left translation, we may assume
that the ball is centered at the identity. Indeed, left translation
preserves $d$ and $m$ and replaces $E$ by a planar translate,
without changing the constants in our estimates.

Let $D=D(0,r)$, $I=(-r^2,r^2)$ and $Q=D\times I$.
By \eqref{eq:gauge}, $B_d(0,c_0r)\subset Q\subset B_d(0,C_0r)$
for fixed $0<c_0<1<C_0$. We will prove that, for some
$c_u\in\mathbb R$ and a uniform constant $C_2\geq C_0$,
\begin{equation}\label{eq:box-estimate}
 \fint_Q|u-c_u|\,d\sigma
 \lesssim r\fint_{B_d(0,C_2r)}g\,d\sigma.
\end{equation}
Since $\sigma(Q)\asymp\sigma(B_d(0,c_0r))$, this implies
the desired Lipschitz estimate on $B_d(0,c_0r)$ with dilation
$C_2/c_0$.

Let $L_0,L_1$ be as in Lemma~\ref{lem:short-curve}.
Fix $x,y\in D$ and let $\gamma:[0,\ell]\to\mathbb R^2$ be a
curve from $x$ to $y$ parametrized by arc length, with $\ell\leq L_0r$.
Its horizontal lift starting at $(x,t)$ is
$(\gamma(s),t+A_\gamma(s))$, where
\[
 A_\gamma(s)=\tfrac12\int_0^s\omega(\gamma(v),\dot\gamma(v))\,dv.
\]
Since $\gamma$ stays in $(1+L_0)D$, we have
$|A_\gamma(s)|\leq\tfrac12(1+L_0)L_0r^2$. Set
\[
 M=2+(1+L_0)L_0,\qquad J=(-Mr^2,Mr^2),\qquad
 H(z)=\fint_J g(z,t)\,dt.
\]
Then $I+A_\gamma(s)\subset J$ for every $s$. The function $H$
is bounded and Borel, so Lemma~\ref{lem:short-curve} applies.

For $c\in\mathbb R$, the upper gradient inequality along the lift gives
\[
 |u(x,t)-c|
 \leq |u(y,t+A_\gamma(\ell))-c|
 +\int_0^\ell g(\gamma(s),t+A_\gamma(s))\,ds.
\]
Averaging over $t\in I$, using Fubini's theorem and $|J|/|I|=M$,
we obtain
\[
 \fint_I|u(x,t)-c|\,dt
 \leq M\fint_J|u(y,t)-c|\,dt+M\int_\gamma H\,ds.
\]
The first term on the right is independent of $\gamma$.
Taking the infimum over these curves and applying
\eqref{eq:cost-path} gives the pointwise estimate
\[
 \fint_I|u(x,t)-c|\,dt
 \lesssim \fint_J|u(y,t)-c|\,dt+T(x)+T(y).
\]

By Lemma~\ref{lem:uniform-porosity} and projection, there exists
a disk $D_*=D(z_*,\vartheta r)\subset D$ on which
$\rho\geq\vartheta r$. Put $Q_*=D_*\times J$.
Since $D\subset(2/\vartheta)D_*$, doubling gives
$\alpha(D_*)\asymp\alpha(D)$. Averaging the preceding estimate
over $x\in D$ and $y\in D_*$ with respect to $\alpha$ yields
\begin{equation}\label{eq:lift-average}
 \fint_Q|u-c|\,d\sigma
 \lesssim \fint_{Q_*}|u-c|\,d\sigma
 +r\fint_{L_1D\times J}g\,d\sigma.
\end{equation}
Indeed, by \eqref{eq:cost-average} and the definition of $H$,
\[
 \fint_{D_*}T\,d\alpha
 \lesssim\fint_D T\,d\alpha
 \lesssim r\fint_{L_1D}H\,d\alpha
 =r\fint_{L_1D\times J}g\,d\sigma.
\]

Put $h=\rho(0)+r$. We have $\rho\asymp h$ throughout the
$\vartheta r/2$-neighborhood of $\overline{Q_*}$ in the metric $d$.
Indeed, there $\rho\geq\vartheta r/2$ and
$|\rho-\rho(0)|\leq2r$. The first bound gives the required lower
estimate if $\rho(0)<4r$, and the second gives it otherwise.

Let $\lambda_0$ be the dilation in the unweighted $(1,1)$-Poincaré
inequality on $(\mathbb H^1,d,m)$ \cite[Proposition~11.17]{HajlaszKoskela2000}. Set $a=\vartheta/(20\lambda_0)$ and choose
a maximal $ar$-separated set $\{q_1,\ldots,q_N\}$ in
$\overline{Q_*}$. The balls $U_i=B_d(q_i,ar)$ cover
$\overline{Q_*}$. The balls $B_d(q_i,ar/3)$ are disjoint and
lie in $B_d(0,Cr)$ for a fixed $C$ by \eqref{eq:gauge}.
Thus \eqref{eq:haar-ball} gives a uniform bound on $N$.
The intersection graph of the $U_i$ is connected since
$\overline{Q_*}$ is connected and meets every $U_i$.

Choose $C_2\geq C_0$ so that $B_d(0,C_2r)$ contains
$L_1D\times J$ and all the balls $5\lambda_0 U_i$.
Since $5\lambda_0 a<\vartheta/2$, we have
$d\sigma\asymp h^b\,dm$ on each $5\lambda_0 U_i$.
In particular, by \eqref{eq:lift-ball-mass} and the product
structure of $\sigma$,
\[
 \sigma(U_i)\asymp\sigma(Q_*)\asymp\sigma(L_1D\times J)
 \asymp\sigma(B_d(0,C_2r))\asymp r^4h^b.
\]
Comparing the weighted and unweighted averages and applying
the unweighted inequality on $5U_i$, we obtain
\[
 \begin{aligned}
 \fint_{5U_i}|u-u_{5U_i,\sigma}|\,d\sigma
 &\lesssim\fint_{5U_i}|u-u_{5U_i,m}|\,dm\lesssim r\fint_{5\lambda_0 U_i}g\,dm
 \lesssim r\fint_{B_d(0,C_2r)}g\,d\sigma.
 \end{aligned}
\]
If $U_i\cap U_j\ne\varnothing$, then $U_i\subset 5U_i\cap 5U_j$.
Averaging over $U_i$ and using doubling, we obtain
\[
 \begin{aligned}
 |u_{5U_i,\sigma}-u_{5U_j,\sigma}|
 &\leq\sum_{k\in\{i,j\}}\frac{\sigma(5U_k)}{\sigma(U_i)}
 \fint_{5U_k}|u-u_{5U_k,\sigma}|\,d\sigma\lesssim r\fint_{B_d(0,C_2r)}g\,d\sigma.
 \end{aligned}
\]
Set $c_u=u_{5U_1,\sigma}$. Summing along a path of at most $N-1$
edges from $U_1$ to $U_i$ gives the same bound for
$|u_{5U_i,\sigma}-c_u|$. Since $N$ is uniformly bounded and
$\sigma(5U_i)\asymp\sigma(Q_*)$, it follows that
\[
 \fint_{Q_*}|u-c_u|\,d\sigma
 \leq\sum_{i=1}^N\frac{\sigma(5U_i)}{\sigma(Q_*)}
       \fint_{5U_i}|u-c_u|\,d\sigma
 \lesssim r\fint_{B_d(0,C_2r)}g\,d\sigma.
\]
Taking $c=c_u$ in \eqref{eq:lift-average} and using
$\sigma(L_1D\times J)\asymp\sigma(B_d(0,C_2r))$ proves
\eqref{eq:box-estimate}.
\end{proof}

\begin{proof}[Proof of Theorem~\ref{thm:deformation}\textup{(ii)}]
Set $b=3(\beta-1)$. Since $d\mu_E=\rho^{4(\beta-1)}\,dm$,
Theorem~\ref{thm:criterion} reduces the endpoint inequality in
the deformed space to the weak $(1,1)$-Poincaré inequality on
$(\mathbb H^1,d,\sigma_b)$. By Proposition~\ref{prop:weighted-lift},
this is equivalent to \eqref{eq:sharp-chain}, since $1+b=3\beta-2$.
\end{proof}

\section{Sharp Poincaré ranges and cylinder dimension}\label{sec:poincare-failure}

In this section we prove Theorems~\ref{thm:poincare-failure}
and~\ref{thm:dimension}. Let $K=E_0$ be the boundary of the classical
Koch snowflake with initial side length one. We use the notation
\[
 \beta_0=\frac{\log 4}{\log 3},\qquad
 \beta_c=\frac{2+\beta_0}{3},\qquad
 p_\beta=4-\frac{2+\beta_0}{\beta}.
\]
The largest chain exponent of $K$ determines both $\beta_0$ and
$\beta_c$. For $\beta_c<\beta\leq\beta_0$, we show that the weak
$(1,p)$-Poincaré inequality holds precisely when $p$ exceeds the
codimension $p_\beta$ of $K\times\mathbb R$ in the deformed metric.

\subsection{Geometry of the Koch snowflake}\label{subsec:koch}

Assign an interval of length one to each side of the initial
triangle. At each stage of the Koch construction, divide every
parameter interval into four equal parts, one for each new segment.
The piecewise linear parametrizations converge uniformly to a
continuous surjection
\[
 k:\mathbb R/(3\mathbb Z)\longrightarrow K.
\]
Let $\ell$ denote the shorter arc distance on the parameter circle
and let $\kappa=k_\#ds$ be the pushforward of its length measure.
For background on self-similar sets, see
\cite{Hutchinson1981,Mattila1995,TysonWu2005}.

\begin{lemma}\label{lem:koch}
The map $k$ is a homeomorphism. There exists $C\geq1$ such
that the following estimates hold.
\begin{enumerate}
\item For all $s,t\in\mathbb R/(3\mathbb Z)$,
\begin{equation}\label{eq:koch-parameter}
 C^{-1}\ell(s,t)\leq|k(s)-k(t)|^{\beta_0}\leq C\ell(s,t).
\end{equation}
\item Every finite sequence $z_0,\ldots,z_n\in K$ satisfies
\begin{equation}\label{eq:koch-chain}
 |z_n-z_0|^{\beta_0}\leq C\sum_{i=0}^{n-1}|z_{i+1}-z_i|^{\beta_0}.
\end{equation}
\item For $0<h\leq1$,
\begin{equation}\label{eq:koch-tube}
 \mathcal L^2\!\left(
 \{z\in\mathbb R^2:\operatorname{dist}(z,K)<h\}
 \right)\leq Ch^{2-\beta_0}.
\end{equation}
\item For $z\in K$ and $0<r\leq1$,
\begin{equation}\label{eq:koch-regular}
 C^{-1}r^{\beta_0}\leq\kappa(D(z,r))\leq Cr^{\beta_0}.
\end{equation}
\end{enumerate}
\end{lemma}

\begin{proof}
Let $\Gamma$ be one of the three Koch arcs corresponding to the initial
sides. For $x,y\in \Gamma$, the subarc $\Gamma_{xy}$ joining them satisfies
\[
 \mathcal H^{\beta_0}(\Gamma_{xy})\asymp |x-y|^{\beta_0}
\]
by \cite{TysonWu2005}. Each level-$j$ subarc is a copy
of $\Gamma$ scaled by $3^{-j}$, so its $\mathcal H^{\beta_0}$-measure is
$4^{-j}\mathcal H^{\beta_0}(\Gamma)$. For $4$-adic endpoints $s,t$ in the parameter interval
of $\Gamma$, additivity of Hausdorff measure on adjacent
subarcs gives
\[
 \mathcal H^{\beta_0}(\Gamma_{k(s)k(t)})
 =|s-t|\,\mathcal H^{\beta_0}(\Gamma).
\]
Consequently,
\[
 |k(s)-k(t)|^{\beta_0}\asymp |s-t|.
\]
By the continuity of $k$ and the density of the $4$-adic
endpoints, this estimate extends to all $s,t$ in the
same initial interval.

Each initial arc lies in the outward isosceles triangle with base
angles $\pi/6$, since the four defining similarities map this
triangle into itself. Suppose $x=k(s)$ and $y=k(t)$ lie on distinct
initial arcs meeting at $a$. The corresponding sectors at $a$ are
separated by an angle of at least $\pi/3$, so
$|x-y|\asymp |x-a|+|y-a|$. Let $L$ be the sum of the two
parameter distances to this endpoint within the respective
initial intervals. Then $L\leq2$ and
\[
 |x-y|^{\beta_0}
 \asymp |x-a|^{\beta_0}+|y-a|^{\beta_0}
 \asymp L\asymp\min\{L,3-L\}=\ell(s,t).
\]
This proves \eqref{eq:koch-parameter}. In particular, $k$ is
injective and hence a homeomorphism by compactness. Applying
the triangle inequality for $\ell$ to the preimages of the
vertices gives \eqref{eq:koch-chain}.

For $0<h\leq1$, choose $j\geq0$ so that $3^{-j}\leq h<3^{1-j}$.
Each of the $3\cdot4^j$ level-$j$ arcs has diameter at most $h$.
Its $h$-neighborhood is therefore contained in a disk of radius $2h$.
Since $4^j\asymp h^{-\beta_0}$, summing the areas proves
\eqref{eq:koch-tube}.
Finally, by \eqref{eq:koch-parameter}, $k^{-1}(D(k(s),r))$
contains an $\ell$-ball centered at $s$ of radius $cr^{\beta_0}$
and is contained in one of radius $Cr^{\beta_0}$. Comparing their
lengths proves \eqref{eq:koch-regular}.
\end{proof}

By the Jordan curve theorem, $\mathbb R^2\setminus K$ has a bounded component $\Omega$
and an unbounded component, with common boundary $K$. We set
\[
 S=K\times\mathbb R,\qquad V=\Omega\times\mathbb R,\qquad
 \rho=\rho_K,\qquad\mu=\mu_\beta.
\]
Thus $\partial V=S$, and every neighborhood of a point of $S$ meets both $V$ and the
interior of its complement.

\subsection{Thresholds for metric doubling and the endpoint inequality}\label{subsec:thresholds}

For $s\geq1$, the chain inequality of order $s$ holds on $K$
if and only if $s\leq\beta_0$. Indeed, when $s\leq\beta_0$,
this follows from \eqref{eq:koch-chain} and the subadditivity of
$t\mapsto t^{s/\beta_0}$. For $s>\beta_0$, consider the successive
endpoints of the level-$j$ subarcs of a single initial Koch arc.
The first and last points are one unit apart, whereas the sum of
the $s$-powers of the edge lengths is
\[
 4^j3^{-js}=3^{j(\beta_0-s)}\longrightarrow0.
\]

\begin{proof}[Proof of Theorem~\ref{thm:poincare-failure}\textup{(i)}]
For $1<\beta\leq\beta_0$, the preceding chain inequality allows
us to apply Theorem~\ref{thm:deformation}\textup{(i)} to $K$.
This gives all the assertions in this range, since
$\mu_\beta\asymp\mathcal H^4_{\delta_\beta}$. For $\beta=1$,
we have $\mu_1=m$ and $D_m\asymp d$ by \eqref{eq:haar-ball},
so the same conclusions hold.

Conversely, let $\beta>1$. Since $K$ is a $\beta_0$-snowflake set,
\eqref{eq:lift-ball-mass} applies with $E=K$ and $b=4(\beta-1)$
for every such $\beta$. In particular, $\mu_\beta$ is doubling and
\[
 \mu_\beta(B_d(x,r))\asymp r^{4\beta}
 \quad(x\in S),\qquad
 D_{\mu_\beta}(x,y)\asymp d(x,y)^\beta
 \quad(x,y\in S).
\]
The second estimate follows from the first and \eqref{eq:Dmu}.

Suppose that $\mu_\beta$ is metric doubling and fix a metric
$\delta_\beta\asymp D_{\mu_\beta}$. Given any finite chain
$z_0,\ldots,z_n$ in $K$, horizontally lift the polygonal path
through its vertices. The lifted vertices $q_0,\ldots,q_n$ lie
in $S$ and satisfy $d(q_i,q_{i+1})=|z_i-z_{i+1}|$, since projection
is $1$-Lipschitz and the lifted segment has this length. Thus
\[
 \begin{aligned}
 |z_n-z_0|^\beta
 &\leq d(q_0,q_n)^\beta\lesssim\delta_\beta(q_0,q_n)\leq\sum_{i=0}^{n-1}\delta_\beta(q_i,q_{i+1})
 \lesssim\sum_{i=0}^{n-1}|z_{i+1}-z_i|^\beta.
 \end{aligned}
\]
Hence $\beta\leq\beta_0$, as claimed.
\end{proof}

Fix $1\leq\beta\leq\beta_0$ and write $\delta=\delta_\beta$ and
$\nu=\nu_\beta$ as in Theorem~\ref{thm:poincare-failure}.
Then $\nu\asymp\mu$. For $\beta>1$, Theorem~\ref{thm:deformation}\textup{(ii)}
and the chain calculation above give
\begin{equation}\label{eq:koch-endpoint}
 1\in\mathcal P_\beta
 \quad\Longleftrightarrow\quad
 3\beta-2\leq\beta_0
 \quad\Longleftrightarrow\quad
 \beta\leq\beta_c.
\end{equation}
In particular, the endpoint is attained at $\beta=\beta_c$,
since $3\beta_c-2=\beta_0$. For $\beta=1$, the same conclusion follows from
$\mu_1=m$, $\delta_1\asymp d$ and the unweighted inequality
\cite[Proposition~11.17]{HajlaszKoskela2000}.  Hölder's inequality
now gives $\mathcal P_\beta=[1,\infty)$ for $1\leq\beta\leq\beta_c$.

To determine $\mathcal P_\beta$ for $\beta_c<\beta\leq\beta_0$,
we first compute the Hausdorff dimension of $S$ throughout the
metric doubling range. In what follows, constants may depend on
$K$, $\beta$, the normalization of $d$ and the comparison constant
for $\delta$. In the Poincaré estimates they may also depend on $p$.

\subsection{Codimension of the separating cylinder}\label{sec:cylinder-geometry}

Let $\xi=\kappa\otimes\mathcal L^1$ on $S=K\times\mathbb R$,
where $\kappa$ is the measure from Section~\ref{subsec:koch}.

\begin{proposition}\label{prop:cylinder-dimension}
There are $r_0,R_0>0$ such that, uniformly for $p\in S$,
\begin{align}
 \xi(B_d(p,r)\cap S)&\asymp r^{\beta_0+2}
 &&(0<r\leq r_0),\label{eq:cylinder-original-growth}\\
 \xi(B_\delta(p,R)\cap S)&\asymp R^{(\beta_0+2)/\beta}
 &&(0<R\leq R_0).\label{eq:cylinder-deformed-growth}
\end{align}
Consequently,
\begin{equation}\label{eq:cylinder-dimensions}
 \dim_{\mathrm H}(S,d)=\beta_0+2,
 \qquad
 \dim_{\mathrm H}(S,\delta)=\frac{\beta_0+2}{\beta}.
\end{equation}
The constants depend only on the fixed Koch curve, $\beta$, the normalization of $d$,
and the comparison constants for $\delta$.
\end{proposition}

\begin{proof}
For $p=(z_0,t_0)\in S$, the translated box used in Section~\ref{sec:planar-test} has the
coordinate description
\begin{equation}\label{eq:cylinder-tilted-box}
 \mathcal Q_p(r)=
 \left\{(z,t):
 |z-z_0|<r,\quad
 \left|t-t_0-\tfrac12\omega(z_0,z)\right|<r^2
 \right\}.
\end{equation}
The two-point estimate \eqref{eq:two-point-gauge} gives constants $c,C>0$, independent
of $p$ and $r$, such that
\begin{equation}\label{eq:cylinder-box-inclusions}
 \mathcal Q_p(cr)\subset B_d(p,r)\subset\mathcal Q_p(Cr).
\end{equation}
The vertical interval in \eqref{eq:cylinder-tilted-box} has length $2r^2$ independently
of its center. Thus Fubini's theorem and \eqref{eq:koch-regular} give, for $0<r\le1$,
\begin{equation}\label{eq:tilted-volume}
 \xi(\mathcal Q_p(r)\cap S)
 =2r^2\kappa(D(z_0,r))
 \asymp r^{2+\beta_0}.
\end{equation}
Taking $Cr_0\le1$ in \eqref{eq:cylinder-box-inclusions} proves
\eqref{eq:cylinder-original-growth}. The factor $r^2$ in \eqref{eq:tilted-volume} is the
contribution of the central direction.

As in the proof of Theorem~\ref{thm:poincare-failure}\textup{(i)},
there is $A\geq1$ such that
\[
 A^{-1}d(p,q)^\beta\leq\delta(p,q)\leq A d(p,q)^\beta
 \qquad(p,q\in S).
\]
It follows that
\begin{equation}\label{eq:cylinder-restricted-balls}
 B_d\bigl(p,(R/A)^{1/\beta}\bigr)\cap S
 \subset B_\delta(p,R)\cap S
 \subset B_d\bigl(p,(AR)^{1/\beta}\bigr)\cap S.
\end{equation}
Choose $R_0$ so that $(AR_0)^{1/\beta}\le r_0$. Then \eqref{eq:cylinder-original-growth}
and \eqref{eq:cylinder-restricted-balls} imply \eqref{eq:cylinder-deformed-growth}.

For either restricted metric $\tau$, let $q$ denote the corresponding
growth exponent in \eqref{eq:cylinder-original-growth} or
\eqref{eq:cylinder-deformed-growth}. The compact sets
$S_N=K\times[-N,N]$, $N\geq1$, exhaust $S$. A maximal
$\varepsilon$-separated subset of $S_N$ has at most
$C_N\varepsilon^{-q}$ points for all sufficiently small
$\varepsilon$. Indeed, the disjoint balls of radius $\varepsilon/3$
centered at these points have $\xi$-measure at least
$c\varepsilon^q$ and lie in a fixed compact neighborhood of $S_N$
in $S$, since both metrics are proper. The concentric
$\varepsilon$-balls cover $S_N$, so $\dim_{\mathrm H}(S,\tau)\leq q$
by countable stability. The reverse inequality follows from the
upper growth bound and the mass distribution principle
\cite{Mattila1995} applied to $\xi|_{S_1}$.
This proves \eqref{eq:cylinder-dimensions}.
\end{proof}

By Theorem~\ref{thm:poincare-failure}\textup{(i)}, the ambient
space is Ahlfors $4$-regular. Thus \eqref{eq:cylinder-dimensions}
identifies the codimension of $S$ as
\[
 4-\dim_{\mathrm H}(S,\delta)
 =4-\frac{2+\beta_0}{\beta}=p_\beta.
\]
In particular, $p_{\beta_c}=1$ and
$p_{\beta_0}=3-2/\beta_0=3-\log 3/\log 2$.
Throughout the next three subsections, assume that
$\beta_c<\beta\leq\beta_0$, so that $p_\beta>1$.

\subsection{The Poincaré inequality above the codimension}\label{subsec:positive}

To pass from a weighted $(1,1)$-Poincaré inequality in $d$ to a
$(1,p)$-Poincaré inequality in $\delta$, we will use Hölder's
inequality. The resulting exponent of $\rho$ may be negative.

\begin{lemma}\label{lem:koch-moments}
For every $\tau>\beta_0-2$ and every ball $B=B_d(x,r)$,
\begin{equation}\label{eq:koch-moments}
 \int_B \rho^\tau\,dm
 \lesssim_\tau r^4(\rho(x)+r)^\tau.
\end{equation}
Moreover, for every disk $D=D(z,r)$ and every
$0<h\leq r$,
\begin{equation}\label{eq:local-koch-tube}
 \mathcal L^2(D\cap\{\rho<h\})
 \lesssim r^{\beta_0}h^{2-\beta_0}.
\end{equation}
\end{lemma}

\begin{proof}
We first prove \eqref{eq:local-koch-tube}.
Suppose that $r\leq1$. If $K\cap 2D$ is empty,
the estimate is immediate.
Otherwise, choose a maximal $h$-separated subset of $K\cap 2D$.
The disjoint disks of radius $h/3$ centered at the chosen points
have $\kappa$-measure at least $ch^{\beta_0}$ each by
\eqref{eq:koch-regular}. They all lie in a disk of radius $5r$
centered at one of these points. This disk has $\kappa$-measure
at most $Cr^{\beta_0}$ by \eqref{eq:koch-regular} if $5r\leq1$,
and by finiteness of $\kappa$ otherwise. There are therefore at
most $C(r/h)^{\beta_0}$ points. The disks of radius $2h$ about
them cover $D\cap\{\rho<h\}$, proving \eqref{eq:local-koch-tube}.
For $h\leq1<r$, the claim follows from \eqref{eq:koch-tube}.
For $1<h\leq r$, the entire $h$-neighborhood of $K$ has area
at most $Ch^2\leq Cr^{\beta_0}h^{2-\beta_0}$.

We now prove \eqref{eq:koch-moments}. If $\tau\geq0$, use
$\rho\leq\rho(x)+r$ on $B$. If $\rho(x)\geq2r$, then
$\rho\asymp\rho(x)+r$ on $B$. It remains to consider
$\beta_0-2<\tau<0$ and $\rho(x)<2r$.
The vertical fibers of $B$ have length at most $Cr^2$ by
\eqref{eq:two-point-gauge}. Applying \eqref{eq:local-koch-tube}
to $D(\pi(x),r)$, we obtain
\[
 m(B\cap\{\rho<h\})\lesssim r^{2+\beta_0}h^{2-\beta_0}
 \qquad(0<h\leq r).
\]
In particular, $m(B\cap S)=0$. Set $h_j=2^{-j}r$ and split the
integral over $\{\rho\geq r\}$ and the layers
$\{h_{j+1}\leq\rho<h_j\}$, $j\geq0$. Then
\[
 \begin{aligned}
 \int_B\rho^\tau\,dm
 &\lesssim r^{4+\tau}
   +r^{2+\beta_0}\sum_{j\geq0}h_{j+1}^\tau h_j^{2-\beta_0}\lesssim_\tau r^{4+\tau}
   \left(1+\sum_{j\geq0}2^{-j(\tau+2-\beta_0)}\right)
 \lesssim_\tau r^{4+\tau}.
 \end{aligned}
\]
Since $\rho(x)+r\asymp r$, this proves \eqref{eq:koch-moments}.
\end{proof}

\begin{proposition}\label{prop:positive}
If $\beta_c<\beta\le\beta_0$ and $p_\beta<p<\infty$, then $(\mathbb H^1,\delta,\nu)$
supports a weak $(1,p)$-Poincaré inequality.
\end{proposition}

\begin{proof}
Since $\nu\asymp\mu$ and upper gradients depend only on the metric,
it suffices to prove the inequality for $\mu$. Put
\[
 a=\beta-1,\qquad b=\beta_0-1,\qquad
 d\mu=\rho^{4a}\,dm,\qquad d\sigma=\rho^b\,dm.
\]
By Proposition~\ref{prop:weighted-lift} and
Section~\ref{subsec:thresholds}, $b$ is the largest exponent
for which $(\mathbb H^1,d,\rho^b\,dm)$ supports a weak
$(1,1)$-Poincaré inequality. Let $\lambda_0$ be its dilation.
Since $\beta>\beta_c$, we have $3a>b$.

Fix $U=B_\delta(x,R)$. With $A$ and $\Phi_x$ as in
\eqref{eq:radial-metric-comparison}, set
$r=2A\Phi_x^{-1}(R)$, $B=B_d(x,r)$ and $h=\rho(x)+r$.
Then $U\subset B$ by \eqref{eq:deformed-ball-inclusions}.
Furthermore, \eqref{eq:Phi-scaling-bounds} gives
$A\Phi_x(\lambda_0r)\leq A(2A\lambda_0)^\beta R$.
Taking $\lambda=2A(2A\lambda_0)^\beta$ and using
\eqref{eq:deformed-ahlfors}, we obtain
\begin{equation}\label{eq:positive-balls}
 U\subset B,\qquad \overline{\lambda_0 B}\subset \lambda U,\qquad
 R\asymp rh^a,\qquad \mu(\lambda U)\asymp\mu(U)\asymp r^4h^{4a}.
\end{equation}
Let $u$ and $g$ be as in \eqref{eq:poincare} on $\lambda U$.
We may assume that $\int_{\lambda U}g^p\,d\mu<\infty$.
Let $\gamma:[0,1]\to\lambda_0 B$ be a $d$-rectifiable curve.
By \eqref{eq:main-distance} and \eqref{eq:weighted-length-distance},
the $\delta$-distance between the endpoints of each subarc is
bounded by a constant times its $\rho^a$-weighted length in $d$.
Summing over partitions and taking the supremum gives
\[
 \operatorname{length}_\delta(\gamma|_{[s,t]})
 \leq C\int_{\gamma|_{[s,t]}}\rho^a\,ds_d
 \qquad(0\leq s<t\leq1).
\]
In particular, $\gamma$ is $\delta$-rectifiable. Since this bound
holds on every subinterval, the corresponding arc length measures
on $[0,1]$ satisfy $ds_\delta\leq C(\rho\circ\gamma)^a\,ds_d$.
Applying this inequality first to $\min\{g,n\}\circ\gamma$ and
then using monotone convergence, we obtain
\[
 |u(\gamma(0))-u(\gamma(1))|
 \leq\int_\gamma g\,ds_\delta
 \leq C\int_\gamma g\rho^a\,ds_d.
\]
Thus $C\rho^a g$, defined to be zero on $S$, is a $d$-upper
gradient of $u$ on $\lambda_0 B$.

Since $4a>b$ and $\rho\leq h$ on $B$, \eqref{eq:positive-balls}
and \eqref{eq:lift-ball-mass} give
\[
 \frac{\mathbf 1_U\,d\mu}{\mu(U)}
 \lesssim\frac{\mathbf 1_B\,\rho^{4a-b}}{r^4h^{4a}}\,d\sigma
 \leq\frac{\mathbf 1_B}{r^4h^b}\,d\sigma
 \asymp\frac{\mathbf 1_B\,d\sigma}{\sigma(B)}.
\]
Since the two metrics induce the same topology and
$\overline{\lambda_0 B}$ is a compact subset of $\lambda U$,
$u$ is bounded and $d$-continuous on $\lambda_0 B$. Moreover, by \eqref{eq:lift-ball-mass},
\[
 \sigma(\lambda_0B)\asymp\sigma(B)\asymp r^4h^b.
\]
Using $u_{B,\sigma}$ as a comparison constant on $U$ and applying
the weak $(1,1)$-Poincaré inequality on $B$, we obtain
\begin{equation}\label{eq:positive-transfer}
 \begin{aligned}
 \fint_U|u-u_{U,\mu}|\,d\mu
 &\lesssim \fint_B|u-u_{B,\sigma}|\,d\sigma\lesssim r\fint_{\lambda_0 B}\rho^a g\,d\sigma
 \lesssim \frac{r}{r^4h^b}\int_{\lambda_0 B} g\rho^{a+b}\,dm.
 \end{aligned}
\end{equation}
Set $p'=p/(p-1)$. Since $m(S)=0$, we may factor the integrand
off $S$ as
\[
 g\rho^{a+b}=(g\rho^{4a/p})\rho^{a+b-4a/p}.
\]
The exponent in the second factor after applying Hölder's
inequality is $\tau=p'(a+b-4a/p)$. Substituting $a=\beta-1$
and $b=\beta_0-1$, we find
\begin{equation}\label{eq:positive-exponent}
 \tau+2-\beta_0
 =\frac{p\beta-4\beta+2+\beta_0}{p-1}
 =\frac{\beta(p-p_\beta)}{p-1}>0.
\end{equation}
Thus $\tau>\beta_0-2$ precisely when $p>p_\beta$. Hölder's
inequality and Lemma~\ref{lem:koch-moments} on $\lambda_0 B$,
where $\rho(x)+\lambda_0r\asymp h$, give
\[
 \begin{aligned}
 \int_{\lambda_0 B}g\rho^{a+b}\,dm
 &\le\left(\int_{\lambda_0 B}g^p\,d\mu\right)^{1/p}
     \left(\int_{\lambda_0 B}\rho^\tau\,dm\right)^{1/p'}\lesssim_p
 \left(\int_{\lambda U}g^p\,d\mu\right)^{1/p}
 r^{4/p'}h^{a+b-4a/p}.
 \end{aligned}
\]
Substituting into \eqref{eq:positive-transfer} and using \eqref{eq:positive-balls}, we
conclude that
\[
 \fint_U|u-u_{U,\mu}|\,d\mu
 \lesssim_p rh^a
  \left(\frac{1}{r^4 h^{4a}}\int_{\lambda U}g^p\,d\mu\right)^{1/p}
 \asymp R\left(\fint_{\lambda U}g^p\,d\mu\right)^{1/p}.\qedhere
\]
\end{proof}

\subsection{Boundary layers and upper gradients of cutoffs}\label{subsec:boundary-layers}

To prove failure at $p=p_\beta$, we construct cutoffs in the
component $V=\Omega\times\mathbb R$. Let
\[
 v(x)=\operatorname{dist}_\delta(x,\mathbb H^1\setminus V).
\]
Then $v$ is $1$-Lipschitz with respect to $\delta$ and $\{v>0\}=V$.

\Needspace{10\baselineskip}
\begin{lemma}\label{lem:layers}
There exist constants $c,C>0$ such that
\begin{equation}\label{eq:boundary-distance-power}
 c\rho(x)^\beta\leq v(x)\leq C\rho(x)^\beta
 \qquad(x\in V).
\end{equation}
Moreover, for every $x_0\in S$ and $0<\tau\leq R$,
\begin{equation}\label{eq:thin-layer-volume}
 \nu\bigl(B_\delta(x_0,R)\cap\{0<v<\tau\}\bigr)
 \leq C R^{4-p_\beta}\tau^{p_\beta}.
\end{equation}
\end{lemma}

\begin{proof}
If $x=(z,t)\in V$ and $y=(z',t')\notin V$, then
\[
 d(x,y)\geq|z-z'|
 \geq\operatorname{dist}(z,\mathbb R^2\setminus\Omega)=\rho(x).
\]
Thus \eqref{eq:deformed-distance-lower} gives
$v(x)\geq A^{-1}\rho(x)^\beta$, where $A$ is the constant in that
estimate. For the upper bound,
choose $q\in S$ with $d(x,q)=\rho(x)$ as in
\eqref{eq:distance-to-cylinder}. Since $\rho(q)=0$,
\eqref{eq:main-distance} gives
$v(x)\leq\delta(x,q)\lesssim\rho(x)^\beta$.

To prove \eqref{eq:thin-layer-volume}, put
\[
 r=(AR)^{1/\beta},\qquad h=(A\tau)^{1/\beta}.
\]
Then $h\leq r$. By \eqref{eq:deformed-distance-lower} and the
lower bound for $v$ just proved,
\[
 B_\delta(x_0,R)\cap\{0<v<\tau\}
 \subset B_d(x_0,r)\cap\{\rho<h\}.
\]
The vertical fibers of $B_d(x_0,r)$ have length at most $Cr^2$.
Using $\nu\asymp\mu$ and \eqref{eq:local-koch-tube}, we obtain
\[
 \begin{aligned}
 \nu\bigl(B_\delta(x_0,R)\cap\{0<v<\tau\}\bigr)
 &\lesssim h^{4(\beta-1)}r^2
 \mathcal L^2\bigl(D(\pi(x_0),r)\cap\{\rho<h\}\bigr)\\
 &\lesssim r^{2+\beta_0}h^{4(\beta-1)+2-\beta_0}\lesssim R^{4-p_\beta}\tau^{p_\beta},
 \end{aligned}
\]
since $2+\beta_0=\beta(4-p_\beta)$ and
$4(\beta-1)+2-\beta_0=\beta p_\beta$.
\end{proof}

We will average cutoffs on adjacent layers. For this purpose,
we choose upper gradients that vanish on both boundary levels
of each layer.

\begin{lemma}\label{lem:distance-ramp-gradient}
For $0\leq a<b$, define
\[
 \begin{aligned}
 \psi_{a,b}(p)
 &=\min\left\{1,\max\left\{0,\frac{v(p)-a}{b-a}\right\}\right\},\\
 G_{a,b}(p)&=\frac1{b-a}\mathbf{1}_{\{a<v<b\}}(p).
 \end{aligned}
\]
Then $\psi_{a,b}$ is globally Lipschitz with respect to $\delta$ and $G_{a,b}$ is an
upper gradient of $\psi_{a,b}$.
\end{lemma}

\begin{proof}
The Lipschitz bound $(b-a)^{-1}$ follows from that of $v$.
Let $\gamma$ be parametrized by $\delta$-arc length. On
$\{a<v\circ\gamma<b\}$, the derivative of $\psi_{a,b}\circ\gamma$
is bounded in absolute value by $(b-a)^{-1}$ almost everywhere.
On the complement, $\psi_{a,b}\circ\gamma$ takes only the values
$0$ and $1$. A real Lipschitz function has derivative zero almost
everywhere on each of its level sets. Hence
\[
 |(\psi_{a,b}\circ\gamma)'(s)|\leq G_{a,b}(\gamma(s))
 \quad\text{for almost every }s.
\]
Integration proves the upper gradient inequality.
\end{proof}

\subsection{Failure at and below the critical exponent}\label{subsec:critical-poincare}

\begin{proof}[Completion of the proof of Theorem~\ref{thm:poincare-failure}\textup{(ii)}]
By Proposition~\ref{prop:positive}, it remains to exclude
$1\leq p\leq p_\beta$. It suffices to exclude $p=p_\beta$,
since a weak $(1,p)$-Poincaré inequality with $p<p_\beta$
would imply one at $p_\beta$ by Hölder's inequality.

Fix $B=B_\delta(x_0,R)$ with $x_0\in S$. The two metrics induce
the same topology, so $B$ meets both components of
$\mathbb H^1\setminus S$ in nonempty open sets. Thus
$\theta=\nu(B\cap V)/\nu(B)$ lies in $(0,1)$ by Ahlfors regularity.

Fix $\lambda\geq1$. A single cutoff suffices to answer Question~21 of Heinonen
and Semmes in the negative. For $0<\varepsilon<R$, let
$u_\varepsilon=\psi_{0,\varepsilon}$. By
Lemma~\ref{lem:distance-ramp-gradient},
$g_\varepsilon=G_{0,\varepsilon}$ is an upper gradient of
$u_\varepsilon$. Since $p_\beta>1$, \eqref{eq:thin-layer-volume}
gives, as $\varepsilon\downarrow0$,
\[
 \int_{\lambda B}g_\varepsilon\,d\nu
 =\frac{\nu(\lambda B\cap\{0<v<\varepsilon\})}{\varepsilon}
 \lesssim(\lambda R)^{4-p_\beta}\varepsilon^{p_\beta-1}
 \longrightarrow0.
\]
Since $0\leq u_\varepsilon\leq1$ and
$u_\varepsilon\to\mathbf1_V$ pointwise, dominated convergence gives
\[
 \fint_B|u_\varepsilon-(u_\varepsilon)_{B,\nu}|\,d\nu
 \longrightarrow 2\theta(1-\theta)>0.
\]
This rules out the weak $(1,1)$-Poincaré inequality.

To treat $p=p_\beta$, we average cutoffs with disjoint
transition layers. For $j\geq1$, set $a_j=2^{-j}R$ and define
\[
 f_j=\psi_{a_{j+1},a_j},\qquad
 G_j=G_{a_{j+1},a_j}
 =\frac{2}{a_j}\mathbf 1_{\{a_{j+1}<v<a_j\}}.
\]
By Lemma~\ref{lem:distance-ramp-gradient}, $G_j$ is an upper
gradient of $f_j$. Applying \eqref{eq:thin-layer-volume} to
$\lambda B$, we obtain
\[
 \int_{\lambda B}G_j^{p_\beta}\,d\nu
 \leq (2/a_j)^{p_\beta}\nu(\lambda B\cap\{0<v<a_j\})
 \lesssim(\lambda R)^{4-p_\beta}.
\]
At the critical exponent the powers of $a_j$ cancel. To obtain
decay, we average over $N$ layers. Put
\[
 F_N=\frac1N\sum_{j=1}^N f_j,\qquad
 \widetilde G_N=\frac1N\sum_{j=1}^N G_j.
\]
The triangle inequality along curves shows that $\widetilde G_N$
is an upper gradient of $F_N$. Since the sets $\{G_j>0\}$ are
pairwise disjoint,
\begin{equation}\label{eq:endpoint-energy}
 \int_{\lambda B}\widetilde G_N^{\,p_\beta}\,d\nu
 =N^{-p_\beta}\sum_{j=1}^N\int_{\lambda B}G_j^{p_\beta}\,d\nu
 \lesssim(\lambda R)^{4-p_\beta}N^{1-p_\beta}.
\end{equation}
Since $\beta>\beta_c$, we have $p_\beta>1$.
Hence the right-hand side of \eqref{eq:endpoint-energy}
tends to zero as $N\to\infty$.

On the other hand, $f_j$ converges pointwise to $\mathbf 1_V$.
Hence $F_N$ has the same pointwise limit, and $0\leq F_N\leq1$.
Dominated convergence gives $(F_N)_{B,\nu}\to\theta$ and
\begin{equation}\label{eq:endpoint-oscillation}
 \fint_B|F_N-(F_N)_{B,\nu}|\,d\nu
 \longrightarrow \fint_B|\mathbf 1_V-\theta|\,d\nu
 =2\theta(1-\theta)>0.
\end{equation}
A weak $(1,p_\beta)$-Poincaré inequality with dilation $\lambda$
would give, by \eqref{eq:endpoint-energy} and Ahlfors regularity,
\[
 \fint_B|F_N-(F_N)_{B,\nu}|\,d\nu
 \leq C_P R
 \left(\fint_{\lambda B}\widetilde G_N^{\,p_\beta}\,d\nu\right)^{1/p_\beta}
 \lesssim \frac{C_P}{\lambda}N^{1/p_\beta-1}\longrightarrow0.
\]
This contradicts \eqref{eq:endpoint-oscillation}. Together with
\eqref{eq:koch-endpoint} and Proposition~\ref{prop:positive},
this proves \eqref{eq:koch-spectrum}.
\end{proof}

\subsection{Cylinders of equal dimension}\label{subsec:equal-dimension}

For the Koch family, \eqref{eq:koch-endpoint} and \eqref{eq:cylinder-dimensions} give
endpoint preservation exactly when $\dim_{\mathrm H}(S,\delta)\ge3$. We now fix the exponent
and vary the planar set.

\begin{proof}[Proof of Theorem~\ref{thm:dimension}]
Fix $\beta=\beta_0$ and put $s=3\beta_0-2$. Since $4^3<3^4$,
we have $1<\beta_0<4/3$ and hence $\beta_0<s<2$.
Set $\theta=4^{-1/s}<1/2$.
Starting with a unit square, retain at each step the four corner
squares of relative side length $\theta$. Translate the resulting
Cantor set $F$ so that $\operatorname{dist}(F,K)>0$ and set
$E_+=F$ and $E_-=F\cup K$.

Suppose $x,y\in F$ first lie in distinct squares at generation $j$. Then
$|x-y|\leq\sqrt2\,\theta^{j-1}$. Any chain in $F$ from $x$ to $y$
must leave the generation-$j$ square containing $x$. Since distinct
generation-$j$ squares are separated by at least
$(1-2\theta)\theta^{j-1}$, such a chain contains an edge of length
at least $(1-2\theta)|x-y|/\sqrt2$. Thus $F$ satisfies the chain
inequality of every order greater than one. The set $K$ satisfies
it at order $\beta_0$ by \eqref{eq:koch-chain}. Any chain in
$F\cup K$ meeting both sets has an edge of length at least
$\operatorname{dist}(F,K)$, while its endpoints are at most
$\operatorname{diam}(F\cup K)$ apart. Hence both $E_+$ and $E_-$
are compact $\beta_0$-snowflake sets.

To compute the dimensions, let $\omega_F$ be the probability
measure assigning mass $4^{-j}$ to each generation-$j$ square.
If $\theta^j\leq r<\theta^{j-1}$ and $z\in F$, the disk $D(z,r)$
meets only a bounded number of generation-$j$ squares by separation.
It contains the generation-$(j+1)$ square of $z$, since
$\sqrt2\,\theta^{j+1}<\theta^j$. Since $\theta^s=1/4$,
we have $\omega_F(D(z,r))\asymp4^{-j}\asymp r^s$.
For $x=(z,t)\in F\times\mathbb R$, Fubini's theorem gives
\[
 (\omega_F\otimes\mathcal L^1)(\mathcal Q_x(r))
 =2r^2\omega_F(D(z,r))\asymp r^{s+2}.
\]
By \eqref{eq:cylinder-box-inclusions} and the covering argument
in Proposition~\ref{prop:cylinder-dimension},
$\dim_{\mathrm H}(F\times\mathbb R,d)=s+2$.

By \eqref{eq:main-distance}, for every
$A\subset S_{E_\pm}$ we have
$
 \operatorname{diam}_{d_{E_\pm}}A
 \asymp(\operatorname{diam}_d A)^{\beta_0}.
$
It follows from the definition of Hausdorff dimension that
\[
 \dim_{\mathrm H}(A,d_{E_\pm})
 =\frac{1}{\beta_0}\dim_{\mathrm H}(A,d).
\]
Since $s+2=3\beta_0$ and $\beta_0<s$, the dimension formula
\eqref{eq:cylinder-dimensions} and stability under finite unions give
\[
 \begin{aligned}
 \dim_{\mathrm H}(S_{E_+},d_{E_+})
 &=\frac{s+2}{\beta_0}=3,\qquad 
 \dim_{\mathrm H}(S_{E_-},d_{E_-})
 &=\max\left\{\frac{s+2}{\beta_0},\frac{\beta_0+2}{\beta_0}\right\}=3.
 \end{aligned}
\]
In both cylinders, $F\times\mathbb R$ accounts for the
full Hausdorff dimension. For $x\in S_{E_+}$ and all
sufficiently small $R>0$, the box estimates above and
\eqref{eq:main-distance} give
\[
 (\omega_F\otimes\mathcal L^1)(B_{d_{E_+}}(x,R))
 \asymp R^{(s+2)/\beta_0}=R^3.
\]
Since $\operatorname{dist}(F,K)>0$, every sufficiently small
$d_{E_-}$-ball centered on $K\times\mathbb R$ meets $S_{E_-}$
only in $K\times\mathbb R$. This intersection has zero
$\mathcal H^3_{d_{E_-}}$-measure because
$(\beta_0+2)/\beta_0<3$.
The chain condition of order $s$ holds on $E_+=F$ but
fails on $E_-=F\cup K$ already for chains in $K$,
since $s>\beta_0$. The endpoint assertion now follows
from Theorem~\ref{thm:deformation}\textup{(ii)}.

\end{proof}

\section*{Acknowledgements}

This work was supported by the National Natural Science
Foundation of China (Grant No. 12471198).

\Needspace{9\baselineskip}

\pdfbookmark[1]{References}{references}

\end{document}